\documentclass[11pt,a4paper,reqno]{amsart}
\usepackage[a4paper,margin=20mm,includeheadfoot]{geometry}
\usepackage{amsmath,amssymb}
\allowdisplaybreaks[4]
\numberwithin{equation}{section}

\newtheorem{theorem}{Theorem}[section]
\newtheorem{lemma}[theorem]{Lemma}
\newtheorem{proposition}[theorem]{Proposition}
\theoremstyle{remark}
\newtheorem{remark}{Remark}[section]

\title[Radially symmetric liquid crystal flows with swirl]{Global radially symmetric
strong solutions and exponential decay for two-dimensional compressible liquid crystal flows with swirl}

\author[J. Liu]{Jieqiong Liu}
\address{School of Mathematical Sciences, Beijing Normal University,
Beijing 100875, China}
\email{ljieqiong0422@163.com}

\author[X. Xu]{Xiaojing Xu}
\address{School of Mathematical Sciences, Beijing Normal University,
Beijing 100875, China}
\email{xjxu@bnu.edu.cn}

\author[L. Yang]{Yang Liu}
\address{College of Mathematics, Changchun Normal University,
Changchun 130032, China}
\email{liuyang0405@ccsfu.edu.cn}

\subjclass[2020]{35Q35, 76A15, 76N10}
\keywords{compressible liquid crystal flow; density-dependent
viscosity; radial symmetry; swirl; vacuum; global strong solution; exponential decay}
\date{7 November 2026}

\usepackage[hidelinks]{hyperref}
\hypersetup{
  pdftitle={Global radially symmetric strong solutions and exponential decay for two-dimensional compressible liquid crystal flows with swirl},
  pdfauthor={Jieqiong Liu, Xiaojing Xu, Yang Liu},
  pdfsubject={Compressible nematic liquid crystal flows},
  pdfkeywords={density-dependent viscosity, radial symmetry, swirl, vacuum, global strong solution, exponential decay}
}

\begin{document}

\begin{abstract}
\label{abstract}
We study compressible nematic liquid crystal flows in a two-dimensional
disk with constant shear viscosity $\mu>0$, bulk viscosity
$\lambda(\rho)=\rho^\beta$, and pressure $P=\rho^\gamma$, subject to
no-slip velocity and Neumann director boundary conditions. For
$\beta\ge1$ and $\gamma>1$, we prove global existence and uniqueness
of strong solutions with arbitrarily large initial data and vacuum,
assuming radial density and spatially radial Cartesian components of
the $\mathbb S^2$-valued director, while allowing nonzero velocity
swirl. No geometric angle condition or initial acceleration
compatibility condition is imposed. The density remains uniformly
bounded in time. We also establish exponential decay of the relative
energy and exponential convergence to a constant equilibrium in
$L^2$ for the density and velocity and in $H^1$ for the director.
\end{abstract}

\maketitle

\section{Introduction and Main Results}\label{introduction-and-main-result}

In this paper, we investigate the initial-boundary value problem for a
simplified compressible nematic liquid crystal system in a two-dimensional
disk $\Omega=B_R\subset\mathbb R^2$ ($R>0$) with density-dependent bulk
viscosity, motivated by the classical Ericksen--Leslie theory
\cite{E61,Leslie68}:
\begin{equation}\label{a1}
\begin{cases}
\rho_t+\operatorname{div}(\rho\boldsymbol u)=0,\\
(\rho\boldsymbol u)_t+\operatorname{div}(\rho\boldsymbol u\otimes\boldsymbol u)
+\nabla P=\mu\Delta\boldsymbol u
+\nabla\big((\mu+\lambda(\rho))\operatorname{div}\boldsymbol u\big)
-\operatorname{div}S,\\
\boldsymbol d_t+\boldsymbol u\cdot\nabla\boldsymbol d
=\Delta\boldsymbol d+|\nabla\boldsymbol d|^2\boldsymbol d,
\qquad |\boldsymbol d|=1.
\end{cases}
\end{equation}
where $\rho\ge0$, $\boldsymbol u\in\mathbb R^2$, and
$\boldsymbol d\in\mathbb S^2$ denote the fluid density, velocity field,
and macroscopic molecular orientation (director), respectively. The
pressure $P$, constant shear viscosity $\mu$, density-dependent bulk
viscosity $\lambda(\rho)$, and Ericksen elastic stress tensor $S$ are
given by
\begin{equation}\label{a2}
\begin{gathered}
P=\rho^\gamma,\qquad \mu>0,\qquad
\lambda(\rho)=\rho^\beta\quad(\gamma>1,\ \beta\ge1),\\
S=\nabla\boldsymbol d\odot\nabla\boldsymbol d
-\frac12|\nabla\boldsymbol d|^2I_2.
\end{gathered}
\end{equation}

We supplement system~\eqref{a1} with the no-slip velocity and
homogeneous Neumann director boundary conditions,
\begin{equation}\label{a4}
\boldsymbol u=0,\qquad \partial_n\boldsymbol d=0
\quad\text{on }\partial\Omega,
\end{equation}
and the initial condition
\begin{equation}\label{a5}
(\rho,\rho\boldsymbol u,\boldsymbol d)|_{t=0}
=(\rho_0,\rho_0\boldsymbol u_0,\boldsymbol d_0)
\quad\text{in }\Omega,
\end{equation}
where $n$ is the outward unit normal to $\partial\Omega$.

We consider radially symmetric configurations in polar coordinates
$(r,\theta)$ of the form
\begin{equation}\label{a6}
\rho(x,t)=\rho(r,t),\qquad
\boldsymbol u(x,t)=v(r,t)\boldsymbol e_r+w(r,t)\boldsymbol e_\theta,
\qquad \boldsymbol d(x,t)=d(r,t),
\end{equation}
where
\[
\boldsymbol e_r=\left(\frac{x_1}{r},\frac{x_2}{r}\right),\qquad
\boldsymbol e_\theta=\left(\frac{x_2}{r},-\frac{x_1}{r}\right).
\]
Here $v$ and $w$ are the radial and angular velocity components,
respectively, and the Cartesian components of the director depend only
on $r$ and $t$. Then \eqref{a1} reduces to
\begin{equation}\label{a14}
\left\{
\begin{aligned}
&\rho_t+(\rho v)_r+\frac{\rho v}{r}=0,\\
&(\rho v)_t+(\rho v^2)_r+\frac{\rho(v^2-w^2)}{r}
=\left[(2\mu+\rho^\beta)\left(v_r+\frac vr\right)-P\right]_r
-\frac12(|d_r|^2)_r-\frac{|d_r|^2}{r},\\
&(\rho w)_t+(\rho vw)_r+\frac{2\rho vw}{r}
=\mu\left(w_r+\frac wr\right)_r,\\
&d_t+vd_r=d_{rr}+\frac{d_r}{r}+|d_r|^2d,\qquad |d|=1.
\end{aligned}
\right.
\end{equation}
with boundary and center regularity conditions
$v=w=d_r=0$ at $r=0,R$.

The strong-solution theory for compressible nematic liquid crystal
flows must address both vacuum and the nonlinear evolution of the
director. Huang, Wang, and Wen \cite{HWW12} established local existence
and uniqueness of strong solutions to the three-dimensional simplified
Ericksen--Leslie system with initial vacuum and an acceleration
compatibility condition, and obtained a continuation criterion
involving the density and the director gradient.

Under a smallness condition on the initial total energy, global strong
solutions allowing large oscillations and vacuum were obtained by Sun
and Zhong \cite{SZ23} in two-dimensional bounded domains, by Liu and
Zhong \cite{LZ24} in three-dimensional bounded domains, and by Wang and
Zhong \cite{WZ23} in three-dimensional exterior domains. Removing the
small-energy restriction is particularly challenging for the coupled
system, since the basic energy law controls the director tension field,
whereas the momentum equation contains the quadratic elastic stress.

A route to large-data solvability is provided by the
Va\u{\i}gant--Kazhikhov viscosity law. For the two-dimensional
compressible Navier--Stokes equations, Va\u{\i}gant and Kazhikhov
\cite{VK95} proved global solvability for large periodic data bounded
away from vacuum when $\beta>3$. Jiu, Wang, and Xin \cite{JWX14}
extended this result to initial vacuum, and Huang and Li \cite{HL16}
lowered the exponent restriction to $\beta>4/3$, also establishing
uniform density bounds and studying long-time behavior under
additional parameter conditions.

For the same exponent range, Huang and Li \cite{HL22} established
global solvability for the two-dimensional Cauchy problem with
far-field vacuum, while Fan, Li, and Li \cite{FLL22} treated general
smooth simply connected bounded domains with Navier-slip velocity
conditions. Fan, Li, and Wang \cite{FLW23} subsequently studied
time-uniform density estimates and exponential convergence in the
Navier-slip and periodic settings. These results rely on effective
viscous flux estimates adapted to the boundary. The no-slip problem
requires a different treatment of the boundary flux and vorticity.

For compressible liquid crystal flows, Zhong \cite{Z21} established
an $L^\infty$ continuation principle in two dimensions under a
geometric condition on the initial director. Zhong and Zhou
\cite{ZZ24} proved global strong solvability for the two-dimensional
Cauchy problem with arbitrary large initial data and vacuum when
$\beta>4/3$, and extended the result to bounded domains with
Navier-slip velocity and Neumann director conditions \cite{ZZ26}.
Their geometric angle condition provides the coercive control of
director derivatives needed to obtain the large-data estimates.

Radial symmetry provides additional analytical structure but does not
by itself exclude center singularities; see Huang and Matsumura
\cite{HMat15} for compressible Navier--Stokes flows and Wang and Huang
\cite{WH18} for compressible liquid crystal flows.
For radial compressible Navier--Stokes equations in a two-dimensional
disk, Huang, Su, Yan, and Yu \cite{HSYY24} obtained global large-data
strong solutions under the no-slip condition for $\beta>1$, with a
time-uniform density bound when
$\max\{1,(\gamma+2)/4\}<\beta\le\gamma$. Huang and Meng \cite{HM25}
allowed nonzero angular velocity and proved global strong solvability,
a uniform density upper bound, and qualitative long-time convergence
for $\beta\ge1$, including vacuum, under an initial acceleration
compatibility condition. Their effective-flux and vorticity estimates
and endpoint density argument provide the fluid framework for the
present work. Related radial large-data results for compressible MHD were obtained
by Huang and Yan \cite{HY24MHD} and Huang, Meng, and Ni
\cite{HMN25MHD}, with the latter also treating the free-boundary
Navier--Stokes problem \cite{HMN25FB}; both works by Huang, Meng,
and Ni include the endpoint $\beta=1$.

For radially symmetric compressible liquid crystal flows, Mei and Yang
\cite{MY26} established global strong solvability, time-uniform density
bounds, and qualitative large-time convergence for arbitrarily large
initial data with vacuum in a two-dimensional disk when $\beta>1$,
with no-slip velocity and Neumann director boundary conditions.
Their radial director estimates permit the removal of the geometric
angle condition, and no initial acceleration compatibility condition
is imposed. Their analysis, however, is restricted to purely radial
velocities and does not cover the endpoint $\beta=1$ or quantitative
decay.

A different approach was developed by Lei and Wang \cite{LW26} for a
planar director taking values in $\mathbb S^1$. For $\beta>4/3$,
they obtained global strong solutions with arbitrary large data and
vacuum, time-uniform density bounds, and exponential decay in
periodic domains and in smooth simply connected bounded domains with
Navier-slip velocity and Neumann director conditions, without the
geometric angle or initial acceleration compatibility condition.
The spatially radial $\mathbb S^2$-valued director in the present
problem has a different structure. For three-dimensional periodic
liquid crystal flows, Liu, Wu, and Zhong \cite{LWZ25} established
exponential stability under suitable uniform density and director
bounds and also studied the persistence of vacuum.

Allowing a nonzero angular velocity $w$ changes two steps in the a
priori estimates for purely radial flow. First, the divergence
$v_r+v/r$ controls the radial part of the velocity gradient, while the
terms $w_r$ and $w/r$ are controlled by the vorticity
$\omega=w_r+w/r$. Following \cite{HM25}, we estimate the effective
viscous flux $G$ and the vorticity jointly and use the div--curl
identity \eqref{a26} to control the full velocity gradient. Since the
Cartesian components of the director depend only on $r$, the elastic
force is purely radial. It enters the equation for $G_r$ in
\eqref{b40}, where its contribution is controlled by estimates derived
from the radial tension field.

Second, the centrifugal term couples $w$ to the radial momentum
balance. After integrating the radial momentum equation and combining
it with the continuity equation, the explicit swirl contribution along
radial characteristics in \eqref{b15} is
\[
-\int_r^R \frac{\rho(s,t)w(s,t)^2}{s}\,ds \le 0.
\]
This sign is favorable for the density upper bound. The elastic
contribution to the boundary flux cancels by \eqref{b16}, and the
remaining elastic term in the characteristic equation is controlled in
time by the director dissipation through \eqref{b11}. These estimates
allow us to use the characteristic argument for the coupled system, with
a separate density estimate at the endpoint $\beta=1$.

The main contributions are to establish global strong solvability
for the coupled system with swirl for the full range $\beta\ge1$,
including arbitrary large initial data and vacuum, without a geometric
angle condition or an initial acceleration compatibility condition,
and to prove exponential convergence to a constant equilibrium.
In particular, the endpoint density argument must accommodate the
elastic stress, and the decay estimate must control the unweighted
velocity and identify the limiting director even in the presence
of vacuum.

Now we state our main results.

\begin{theorem}
\label{Thm 1.1}
For \(\beta\ge1\), \(\gamma>1\), and \(q>2\), let the data have
symmetry~\eqref{a6} and satisfy
\begin{gather}
0\le\rho_0\in W^{1,q}(\Omega),\quad
M_0:=\int_\Omega\rho_0\,dx>0,\quad
\boldsymbol{u}_0\in H_0^1(\Omega;\mathbb R^2),\\*
\boldsymbol{d}_0\in H^2(\Omega;\mathbb S^2),\quad
\partial_{n}\boldsymbol{d}_0=0\quad\text{on }\partial\Omega.
\label{a9}
\end{gather}
Then the problem
\eqref{a1}--\eqref{a5} admits a unique global strong solution with
the same symmetry. For any finite \(T>0\) and \(s=(q+1)/q\), it satisfies
\begin{align}
&\rho\in C([0,T];W^{1,q}),\qquad
  \rho_t\in L^\infty(0,T;L^2),\notag\\
&(\boldsymbol u,\nabla\boldsymbol d)
  \in L^\infty(0,T;H^1)\cap L^2(0,T;H^2)
  \cap L^s(0,T;W^{2,q}),\notag\\
&\boldsymbol d\in C([0,T];H^2),\qquad
  \boldsymbol d_t\in L^2(0,T;H^1),\notag\\
&(\sqrt t\,\boldsymbol u,\sqrt t\,\nabla\boldsymbol d)
  \in L^2(0,T;W^{2,q}),\notag\\
&(\sqrt t\,\nabla^2\boldsymbol u,\sqrt t\,\nabla^3\boldsymbol d)
  \in L^\infty(0,T;L^2),\notag\\
&\sqrt t\,\boldsymbol u_t\in L^2(0,T;H_0^1),\notag\\
&\sqrt t\,\nabla\boldsymbol d_t
  \in L^\infty(0,T;L^2)\cap L^2(0,T;H^1),\notag\\
&\rho\boldsymbol u\in C([0,T];L^2),\qquad
  \sqrt\rho\,\boldsymbol u_t\in L^2(\Omega\times(0,T)).
\label{a10}
\end{align}

Moreover, there exists a positive constant \(C\), independent of \(T\), such that

\begin{align}
\sup_{t\ge0}\bigl(
\|\rho(t)\|_\infty
+\|\boldsymbol{u}(t)\|_{H^1}
+\|\nabla\boldsymbol{d}(t)\|_{H^1}\bigr)&\le C.
\label{a11}
\end{align}

The constant \(C\) depends only on \(\beta\), \(\mu\), \(\gamma\), \(q\), \(\Omega\), \(M_0\),
\(\|\rho_0\|_{W^{1,q}(\Omega)}\), \(\|\boldsymbol u_0\|_{H^1(\Omega)}\),
and \(\|\boldsymbol d_0\|_{H^2(\Omega)}\). No smallness condition,
geometric angle condition on \(\boldsymbol d_0\), or initial
acceleration compatibility condition is imposed.

\end{theorem}

\begin{theorem}\label{thm:exponential-decay}
Under the assumptions of Theorem~\ref{Thm 1.1}, let
\((\rho,\boldsymbol u,\boldsymbol d)\) be the corresponding global
strong solution. Set
\[
\rho_s=\frac{M_0}{|\Omega|}>0.
\]
For \(t\ge0\), define the relative energy by
\[
E(t)=\int_\Omega\left[
\frac12\rho|\boldsymbol u|^2+
\frac{\rho^\gamma-\rho_s^\gamma-
\gamma\rho_s^{\gamma-1}(\rho-\rho_s)}{\gamma-1}
+\frac12|\nabla \boldsymbol d|^2\right]dx.
\]
Then there exist a constant vector \(\boldsymbol d_\infty\in\mathbb S^2\) and constants
\(C,\kappa>0\) such that
\begin{equation}\label{eq:decay-theorem-norms}
\|\rho(t)-\rho_s\|_2+\|\boldsymbol u(t)\|_2
+\|\boldsymbol d(t)-\boldsymbol d_\infty\|_{H^1}
\le Ce^{-\kappa t},\qquad t>0.
\end{equation}
Moreover,
\begin{equation}\label{eq:decay-theorem-energy}
E(t)\le CE(0)e^{-2\kappa t},\qquad t\ge0.
\end{equation}
The constants \(C\) and \(\kappa\) depend only on \(\beta\), \(\mu\), \(\gamma\), \(q\), \(\Omega\), \(M_0\),
\(\|\rho_0\|_{W^{1,q}(\Omega)}\), \(\|\boldsymbol u_0\|_{H^1(\Omega)}\),
and \(\|\boldsymbol d_0\|_{H^2(\Omega)}\). They are
independent of the final time and of any positive density lower bound.
\end{theorem}

\begin{remark}[Relation to the preceding global theories]
\label{rem:swirl-compatibility}
For constant $\boldsymbol d_0$, the director stays constant and the
system reduces to Navier--Stokes flow with swirl. In this case,
Theorem~\ref{Thm 1.1} removes the acceleration compatibility imposed
in \cite{HM25}, with initial traces and time-weighted regularity as
specified in \eqref{a10}, and
Theorem~\ref{thm:exponential-decay} gives a quantitative decay rate.
\end{remark}

\begin{remark}[Director symmetry and initial traces]
\label{rem:geometric-compatibility}
The assumption $\boldsymbol d(x,t)=d(r,t)$ means that the Cartesian
components of the director are independent of the angular variable;
it does not include general angle-dependent equivariant directors.
At $t=0$, velocity data are attained through the momentum trace in
\eqref{a5}. In particular, no initial $L^2$ bound on
$\sqrt{\rho_0}\dot{\boldsymbol u}(0)$ is assumed. The time-weighted
regularity in \eqref{a10} accommodates this weaker initial trace.
\end{remark}

\begin{remark}[Exponential decay in the presence of vacuum]
\label{rem:vacuum-exponential-decay}
The basic energy controls the density-weighted kinetic energy
$\|\sqrt\rho\boldsymbol u\|_2^2$, while its dissipation controls
$\|\nabla\boldsymbol u\|_2^2$ in time. These bounds alone do not give
pointwise-in-time exponential decay of $\|\boldsymbol u\|_2$ when
vacuum is present. After obtaining decay of the relative energy, we
use the positive conserved mass, the uniform $H^1$ velocity bound,
and the decaying density fluctuation to establish
\eqref{eq:unweighted-velocity-comparison} and recover the unweighted
velocity decay. Integrating the evolution of the director mean then
identifies the limiting unit vector $\boldsymbol d_\infty$.
\end{remark}

We briefly outline the main estimates. First, the radial tension-field
decomposition yields time-integrated $L^\infty$ and uniform $L^4$
bounds for $\nabla\boldsymbol d$ before the density upper bound is
obtained. The radial structure and boundary conditions also yield a
cancellation of the elastic stress in the boundary-flux representation
(see \eqref{b16}). These properties allow us to extend the
effective-flux and vorticity estimates of \cite{HM25} by incorporating
the elastic stress into the energy functional and absorbing the
resulting elastic commutator through director dissipation.

For $\beta>1$, the logarithmic energy estimate and Zlotnik's inequality
give the density upper bound. At $\beta=1$, we adapt the truncated
density moment and Bogovski\u{\i} pressure estimates of
\cite[Section~3.3]{HM25}. The new elastic term in the velocity moment
estimate is controlled by the preceding director bounds, allowing
the critical density estimate to close. Once density is uniformly
bounded, time-weighted derivative estimates provide continuation,
compactness in the vacuum limit, and the regularity needed for
uniqueness.

Finally, a Bogovski\u{\i} correction to the relative energy supplies
the missing density dissipation. The radial tension estimate controls
the director contributions to the modified energy inequality,
leading to exponential decay independently of a positive density
lower bound. The passage from the weighted kinetic energy to the
unweighted velocity and the identification of the limiting director
are then handled as described above.

The remainder of the paper is arranged as follows.
Section~\ref{radial-identities-and-preliminary-tools} contains the
local existence result and auxiliary inequalities.
Section~\ref{sec:energy-and-effective-flux} is devoted to the basic
energy estimates and the effective viscous flux.
Sections~\ref{time-independent-upper-bound-for-the-density} and
\ref{sec:density-bound-beta-one} establish the density upper bound
for $\beta>1$ and $\beta=1$, respectively. In
Section~\ref{higher-order-estimates-with-swirl}, we derive the pressure
and higher-order estimates. Finally, the main theorems are proved in
Section~\ref{sec:proof-theorem-1-1}.

\section{Preliminaries}\label{radial-identities-and-preliminary-tools}

In this section, we give the local existence result and some auxiliary
inequalities. Throughout the paper, we use the notation

\begin{align}
\|f\|_p&=\|f\|_{L^p(\Omega)},
\qquad
\overline f=\frac1{|\Omega|}\int_\Omega f\,dx.
\label{a12}
\end{align}

In the auxiliary inequalities below, \(C\) depends only on \(\Omega\),
and \(C_p\) depends only on \(\Omega\) and \(p\), unless otherwise indicated.

We use the positive-density local existence theorem of Mei and Yang
\cite[Lemma~2.1]{MY26}. Their local result is stated for the full
two-dimensional system with \(\lambda(\rho)=\rho^\beta\) and the
Dirichlet--Neumann boundary conditions, and allows \(\beta\ge1\).
We record only the regularity supplied by that result; the additional
estimates needed for continuation are established below.

\begin{lemma}
\label{lem:local}
Let \(\beta\ge1\), \(\gamma>1\), and \(q>2\). Assume that
\begin{equation}
\begin{gathered}
\rho_0\ge\delta>0,\qquad \rho_0\in H^2(\Omega),\qquad
\boldsymbol u_0\in H^2(\Omega;\mathbb R^2)\cap H_0^1(\Omega;\mathbb R^2),\\
\boldsymbol d_0\in H^2(\Omega;\mathbb S^2),\qquad
\partial_n\boldsymbol d_0=0\quad\text{on }\partial\Omega.
\end{gathered}
\label{eq:local-data}
\end{equation}
Then there exists \(T_0>0\) such that \eqref{a1}--\eqref{a5} admit
a unique local strong solution on \([0,T_0]\), staying away from
vacuum. With \(s=1+1/q\), it satisfies
\begin{equation}
\left\{
\begin{aligned}
&\rho\in C([0,T_0];W^{1,q}),\qquad
  \rho_t\in L^\infty(0,T_0;L^2),\\
&(\boldsymbol u,\nabla\boldsymbol d)
  \in L^\infty(0,T_0;H^1)\cap L^s(0,T_0;W^{2,q}),\\
&(\sqrt t\,\boldsymbol u,\sqrt t\,\nabla\boldsymbol d)
  \in L^2(0,T_0;W^{2,q}),\\
&(\sqrt t\,\nabla^2\boldsymbol u,\sqrt t\,\nabla^3\boldsymbol d)
  \in L^\infty(0,T_0;L^2),\\
&\sqrt t\,\boldsymbol u_t\in L^2(0,T_0;H^1),\\
&\sqrt t\,\nabla\boldsymbol d_t
  \in L^\infty(0,T_0;L^2)\cap L^2(0,T_0;H^1),\\
&\rho\boldsymbol u\in C([0,T_0];L^2),\qquad
  \sqrt\rho\,\boldsymbol u_t\in L^2(\Omega\times(0,T_0)).
\end{aligned}
\right.
\label{eq:local-regularity}
\end{equation}
\end{lemma}

The symmetry \eqref{a6} is preserved by local uniqueness. Indeed, for
\(Q\in SO(2)\), set
\[
\rho_Q(x,t)=\rho(Qx,t),\qquad
\boldsymbol u_Q(x,t)=Q^T\boldsymbol u(Qx,t),\qquad
\boldsymbol d_Q(x,t)=\boldsymbol d(Qx,t).
\]
By the chain rule,
\[
S(\boldsymbol d_Q)(x,t)=Q^TS(\boldsymbol d)(Qx,t)Q.
\]
Thus the transformed fields solve the same system in the disk, with
the same boundary conditions. If the initial data satisfy \eqref{a6},
the transformed initial data agree with the original ones. By uniqueness,
\[
(\rho_Q,\boldsymbol u_Q,\boldsymbol d_Q)
=(\rho,\boldsymbol u,\boldsymbol d).
\]
This preserves both velocity components, including swirl; for the
director, rotations act on the spatial variable with its target
components held fixed.

For the radial velocity with swirl in \eqref{a6}, set

\begin{align}
\operatorname{div}\boldsymbol{u}&=v_r+\frac vr, \quad
\omega=\partial_2u_1-\partial_1u_2=w_r+\frac wr,
\label{a13}
\end{align}

Direct calculation gives the material acceleration and elastic force:

\begin{align}
\dot{\boldsymbol{u}}=\left(v_t+vv_r-\frac{w^2}{r}\right)\boldsymbol e_r+
\left(w_t+vw_r+\frac{vw}{r}\right)\boldsymbol e_\theta,
\label{a16}
\end{align}

and

\begin{align}
\operatorname{div}S
=(\nabla\boldsymbol{d})^T\Delta\boldsymbol{d}
=\left[
\frac12(|d_r|^2)_r
+\frac{|d_r|^2}{r}
\right]\boldsymbol e_r.
\label{a17}
\end{align}
Next, we give the radial velocity estimates; see
\cite[Lemma~2.2]{HM25} and \cite[Lemma~2.3]{HSYY24}.
For completeness, we include the proof.

\begin{lemma}
\label{Lem 2.2}
Let \(\boldsymbol{u}\in H_0^1(\Omega;\mathbb R^2)\) have the form
\[
\boldsymbol{u}=v(r)\boldsymbol e_r+w(r)\boldsymbol e_\theta.
\]
Then

\begin{align}
\|\nabla\boldsymbol{u}\|_2^2=\|\operatorname{div}\boldsymbol{u}\|_2^2+\|\omega\|_2^2, \qquad\|\boldsymbol{u}\|_\infty
\le \frac1{\sqrt{2\pi}}\|\nabla\boldsymbol{u}\|_2.
\label{a26}
\end{align}

Moreover,

\begin{align}
\left\|\frac vr\right\|_2&\le\|\operatorname{div}\boldsymbol{u}\|_2,
\qquad
\left\|\frac wr\right\|_2\le\|\omega\|_2,
\qquad
\overline\omega=0.
\label{a27}
\end{align}

\end{lemma}

\begin{proof}
By density, it suffices to consider smooth fields satisfying the boundary and center regularity
conditions stated above.
By \eqref{a6}, we have
\begin{equation}\label{a28}
|\nabla\boldsymbol u|^2=v_r^2+w_r^2+\frac{v^2+w^2}{r^2}
\end{equation}
Integrating the cross terms gives
\[
\|\operatorname{div}\boldsymbol u\|_2^2
=2\pi\int_0^R\left(v_r^2+\frac{v^2}{r^2}\right)r\,dr,
\qquad
\|\omega\|_2^2
=2\pi\int_0^R\left(w_r^2+\frac{w^2}{r^2}\right)r\,dr.
\]
These prove the first identity in \eqref{a26} and the two weighted bounds
in \eqref{a27}. Weighted Cauchy--Schwarz also yields
\[
v^2(r)+w^2(r)=2\int_0^r(vv_s+ww_s)\,ds
\le\int_0^R\left(v_s^2+w_s^2+\frac{v^2+w^2}{s^2}\right)s\,ds
=\frac1{2\pi}\|\nabla\boldsymbol u\|_2^2.
\]
Finally,
\[
\int_\Omega\omega\,dx=2\pi[rw]_0^R=0,
\]
which completes the proof.
\end{proof}

We will also use the following div--curl estimates with zero boundary
values; see \cite{CZ52,ADN59}, \cite[Chapters~II--III]{Stein70},
and \cite[Chapter~9]{GT77}.

\begin{lemma}
\label{Lem 2.3}
Let \(1<p<\infty\) and
\(\boldsymbol u\in W_0^{1,p}(\Omega;\mathbb R^2)\). Then the first
estimate below holds. If also \(\boldsymbol u\in W^{2,p}(\Omega;\mathbb R^2)\),
the second estimate holds:

\begin{align}
\|\nabla\boldsymbol{u}\|_p
&\le C_p(\|\operatorname{div}\boldsymbol{u}\|_p+\|\omega\|_p), \notag\\
\|\nabla^2\boldsymbol{u}\|_p
&\le C_p(\|\nabla \operatorname{div}\boldsymbol{u}\|_p+\|\nabla\omega\|_p).
\label{a33}
\end{align}

These estimates do not require radial symmetry.

\end{lemma}

The following Neumann estimates follow from elliptic regularity
\cite{ADN59,GT77}. The third-order estimate also uses
\(\overline{\Delta\boldsymbol\phi}=0\) and Poincar\'e's inequality.

\begin{lemma}
\label{Lem 2.4}
Let
\(\boldsymbol\phi\in H^2(\Omega;\mathbb R^m)\) satisfy
\(\partial_n\boldsymbol\phi=0\) on \(\partial\Omega\). The first estimate below holds; if additionally \(\boldsymbol\phi\in H^3(\Omega;\mathbb R^m)\), the second estimate holds:

\begin{align}
\|\nabla^2\boldsymbol\phi\|_2&\le C\|\Delta\boldsymbol\phi\|_2, \notag\\
\|\nabla^3\boldsymbol\phi\|_2&\le C\|\nabla\Delta\boldsymbol\phi\|_2.
\label{a35}
\end{align}

In particular, these estimates apply to the director field.

\end{lemma}

The next lemma concerns the Bogovski\u{\i} operator
\cite{Bog79,Bog80,Galdi11}. Its extension to negative-order spaces
can be found in \cite{BS90} and \cite[Theorem~2.5]{GHH06}.

\begin{lemma}
\label{Lem 2.5}
Let \(1<p<\infty\) and define

\begin{align}
L_0^p(\Omega)&=
\left\{f\in L^p(\Omega):\int_\Omega f\,dx=0\right\}.
\label{a39}
\end{align}

There exists a fixed, time-independent linear operator
\[
\mathcal B:L_0^p(\Omega)\to W_0^{1,p}(\Omega;\mathbb R^2)
\]
such that

\begin{align}
\operatorname{div}\mathcal Bf=f,\quad
\mathcal Bf|_{\partial\Omega}=0, \quad
\|\mathcal Bf\|_{W^{1,p}}&\le C_p\|f\|_p.
\label{a40}
\end{align}

The operator may be chosen so that, for smooth vector fields
\(\boldsymbol F\) satisfying \(\boldsymbol F\cdot n=0\) on \(\partial\Omega\),

\begin{align}
\|\mathcal B(\operatorname{div}\boldsymbol F)\|_p
&\le C_p\|\boldsymbol F\|_p.
\label{a41}
\end{align}

The extension uses mean-zero data in
\((W^{1,p'}(\Omega))'\), where \(p'=p/(p-1)\). In this space the same
operator satisfies
\[
\|\mathcal Bg\|_p\le C_p\|g\|_{(W^{1,p'}(\Omega))'}
\]
whenever \(\langle g,1\rangle=0\).

\end{lemma}

In particular, both estimates apply below since
\(\overline{\rho-\rho_s}=0\) and \((\rho\boldsymbol u)\cdot n=0\).

Finally, we recall the comparison inequality due to Zlotnik
\cite{Zlotnik00}, which will be used to control the density.

\begin{lemma}
\label{Lem 2.6}
Let \(T>0\),
\(y,b\in W^{1,1}(0,T)\), and \(g\in C(\mathbb R)\). Assume

\begin{align}
y'(t)&=g(y(t))+b'(t)\quad\text{for a.e. }t\in(0,T),
\qquad
\lim_{z\to\infty}g(z)=-\infty.
\label{a42}
\end{align}

Suppose that there are \(N_0,N_1\ge0\) such that

\begin{align}
b(t_2)-b(t_1)&\le N_0+N_1(t_2-t_1)
\quad\text{for all }0\le t_1<t_2\le T.
\label{a43}
\end{align}

Choose \(\zeta\in\mathbb R\) such that \(g(z)\le-N_1\) for all \(z\ge\zeta\). Then

\begin{align}
y(t)&\le\max\{y(0),\zeta\}+N_0,
\qquad 0\le t\le T.
\label{a44}
\end{align}

\end{lemma}

We apply this lemma along the characteristics of smooth
positive-density solutions, for which \(\log\rho\) is well defined.

\section{Basic energy estimates and effective viscous flux}\label{sec:energy-and-effective-flux}
In this section, we derive a priori estimates for smooth solutions with
positive density satisfying \eqref{a6} and the stated boundary and center regularity conditions. Unless otherwise indicated, the constants depend only on \(\beta\), \(\mu\), \(\gamma\), \(q\), \(\Omega\), \(M_0\),
\(\|\rho_0\|_{W^{1,q}(\Omega)}\), \(\|\boldsymbol u_0\|_{H^1(\Omega)}\),
and \(\|\boldsymbol d_0\|_{H^2(\Omega)}\).
They are independent of \(T\) and of any positive lower bound for \(\rho\).
\subsection{Basic energy and director estimates}\label{basic-energy-and-the-radial-director}

We first give the basic energy estimate.

\begin{lemma}\label{Lem 3.1}
The relative energy defined in Theorem~\ref{thm:exponential-decay} satisfies
\begin{equation}\label{a47}
\begin{aligned}
E(t)+\int_0^t\bigg[&\int_\Omega
\big((2\mu+\rho^\beta)(\operatorname{div}\boldsymbol u)^2+\mu\omega^2\big)dx\\
&+\|\Delta \boldsymbol d+|\nabla \boldsymbol d|^2\boldsymbol d\|_2^2\bigg]ds=E(0).
\end{aligned}
\end{equation}
In particular,
\[
\int_\Omega\rho^\gamma\,dx
\le (\gamma-1)E(0)+|\Omega|\rho_s^\gamma.
\]
\end{lemma}

\begin{proof}
By \eqref{a1}$_1$,
\[
\int_\Omega(\rho-\rho_s)\,dx=0.
\]
Multiplying \eqref{a1}$_2$ by \(\boldsymbol u\), integrating by parts, and using \eqref{a1}$_1$, we obtain
\begin{equation}\label{a48}
\begin{aligned}
&\frac{d}{dt}\int_\Omega\left[\frac12\rho|\boldsymbol u|^2+
\frac{\rho^\gamma-\rho_s^\gamma-\gamma\rho_s^{\gamma-1}(\rho-\rho_s)}{\gamma-1}\right]dx\\
&\qquad+\mu\|\nabla\boldsymbol u\|_2^2
+\int_\Omega(\mu+\rho^\beta)(\operatorname{div}\boldsymbol u)^2\,dx
=\int_\Omega S:\nabla\boldsymbol u\,dx.
\end{aligned}
\end{equation}
Similarly, multiplying \eqref{a1}$_3$ by
\(-\Delta\boldsymbol d-|\nabla\boldsymbol d|^2\boldsymbol d\) and integrating by parts, we obtain
\begin{equation}\label{a49}
\frac12\frac{d}{dt}\|\nabla\boldsymbol d\|_2^2
+\|\Delta\boldsymbol d+|\nabla\boldsymbol d|^2\boldsymbol d\|_2^2
=-\int_\Omega S:\nabla\boldsymbol u\,dx.
\end{equation}
Here the boundary terms vanish by \eqref{a4}, and
\[
\boldsymbol d\cdot\boldsymbol d_t=
\boldsymbol d\cdot\partial_i\boldsymbol d=0.
\]
Adding \eqref{a48} and \eqref{a49}, using \eqref{a26}, and integrating
in time proves \eqref{a47}. Moreover, by the definition of \(E(t)\) and \eqref{a47},
\[
\int_\Omega\rho^\gamma\,dx-|\Omega|\rho_s^\gamma
\le(\gamma-1)E(t).
\]
\end{proof}

Next, we estimate the director by using its radial structure.

\begin{lemma}\label{Lem 3.2}
Let \(\boldsymbol d(x,t)=d(r,t)\) satisfy the stated Neumann and center
regularity conditions. Then
\setcounter{equation}{6}
\begin{equation}\tag{3.7}\label{b2}
\int_0^T\left(
\|\nabla \boldsymbol d\|_\infty^2+\|\nabla \boldsymbol d\|_4^4+
\|\nabla^2\boldsymbol d\|_2^2\right)dt\le C.
\end{equation}
\end{lemma}

\begin{proof}
By \eqref{a6},
\[
|\nabla\boldsymbol d|^2=|d_r|^2,\qquad
\Delta\boldsymbol d=d_{rr}+\frac{d_r}{r},\qquad
|\nabla^2\boldsymbol d|^2=|d_{rr}|^2+\frac{|d_r|^2}{r^2}.
\]
Since
\[
4\pi\int_0^R(d_{rr}+|d_r|^2d)\cdot d_r\,dr
=2\pi[|d_r|^2]_0^R=0, 
\]
we have
\setcounter{equation}{4}
\renewcommand{\theHequation}{\theHsection.a50}
\begin{equation}\tag{3.5}\label{a50}
\|\Delta \boldsymbol d+|\nabla \boldsymbol d|^2\boldsymbol d\|_2^2
=2\pi\int_0^R\left(
|d_{rr}+|d_r|^2d|^2+\frac{|d_r|^2}{r^2}\right)r\,dr.
\end{equation}
\renewcommand{\theHequation}{\theHsection.b1}
For \(0<r\le R\), weighted Cauchy--Schwarz gives
\[
\begin{aligned}
|d_r(r)|^2
&=2\int_0^r d_s\cdot(d_{ss}+|d_s|^2d)\,ds\\
&\le\int_0^R\left(\frac{|d_s|^2}{s}
+|d_{ss}+|d_s|^2d|^2s\right)ds
=\frac1{2\pi}\|\Delta\boldsymbol d+|\nabla\boldsymbol d|^2\boldsymbol d\|_2^2,
\end{aligned}
\]
so that
\begin{equation}\tag{3.6}\label{b1}
\|\nabla \boldsymbol d\|_\infty^2
\le\frac1{2\pi}\|\Delta \boldsymbol d+|\nabla \boldsymbol d|^2\boldsymbol d\|_2^2.
\end{equation}
Moreover, by \eqref{a50},
\[
\|\nabla\boldsymbol d\|_2^2
\le R^2\|\Delta\boldsymbol d+|\nabla\boldsymbol d|^2\boldsymbol d\|_2^2,
\]

\[
\|\nabla\boldsymbol d\|_4^4
\le C \|\Delta\boldsymbol d+|\nabla\boldsymbol d|^2\boldsymbol d\|_2^2.
\]
Using \eqref{a6} and
\[
\boldsymbol d\cdot\Delta\boldsymbol d=-|\nabla\boldsymbol d|^2,
\]
we have
\setcounter{equation}{7}
\renewcommand{\theHequation}{\theHsection.\arabic{equation}}
\begin{equation}\label{b4}
\|\nabla^2\boldsymbol d\|_2^2=\|\Delta\boldsymbol d\|_2^2
=\|\Delta\boldsymbol d+|\nabla\boldsymbol d|^2\boldsymbol d\|_2^2
+\|\nabla\boldsymbol d\|_4^4.
\end{equation}
Thus, by \eqref{a47}, \eqref{a50}, \eqref{b1}, we obtain \eqref{b2}.

Differentiating \eqref{a1}$_3$ with respect to \(x_i\), multiplying by
\(4|\nabla\boldsymbol d|^2\partial_i\boldsymbol d\), and using integration by parts and Young's inequality, we obtain
\begin{equation}\label{b7}
\begin{aligned}
&\frac{d}{dt}\|\nabla\boldsymbol d\|_4^4
+\int_\Omega|\nabla\boldsymbol d|^2|\nabla^2\boldsymbol d|^2\,dx
+\|\nabla(|\nabla\boldsymbol d|^2)\|_2^2\\
&\qquad\le C\left(\|\boldsymbol u\|_\infty^2
+\|\nabla\boldsymbol d\|_\infty^2\right)\|\nabla\boldsymbol d\|_4^4.
\end{aligned}
\end{equation}
By \eqref{a4} and \eqref{a6}, the boundary terms vanish. By \eqref{a26}, \eqref{b1}, and \eqref{a47}, the coefficient on the right-hand side of \eqref{b7} is integrable in time with a bound independent of $T$. Applying Gronwall's inequality to \eqref{b7}, we obtain
\begin{equation}\label{b5}
\sup_{0\le t\le T}\|\nabla\boldsymbol d(t)\|_4^4
\le C,
\end{equation}
using \(\boldsymbol d_0\in H^2(\Omega)\).
\end{proof}

\subsection{Effective viscous flux and density estimates}\label{effective-flux-density-moments-and-logarithmic-energy}

Define
\begin{equation}\label{b8}
\begin{gathered}
G=(2\mu+\rho^\beta)\operatorname{div}\boldsymbol u-(P-\overline P),
\qquad \theta(\rho)=2\mu\log\rho+\rho^\beta/\beta,\\
\xi(r,t)=\int_R^r\rho v\,ds.
\end{gathered}
\end{equation}
Let
\begin{equation}\label{b9}
h(r,t)=\frac12|d_r|^2-\int_r^R\frac{|d_s|^2}{s}\,ds.
\end{equation}
Then
\begin{equation}\label{b10}
h_r=\frac12(|d_r|^2)_r+\frac{|d_r|^2}{r},
\qquad h(R,t)=0,
\qquad -h(r,t)\le\int_0^R\frac{|d_s|^2}{s}\,ds.
\end{equation}
Lemma~\ref{Lem 3.2} implies
\begin{equation}\label{b11}
\int_0^T\left(\int_0^R\frac{|d_s|^2}{s}\,ds
+\|h(t)\|_\infty\right)dt
\le C\int_0^T\|\Delta \boldsymbol d+|\nabla \boldsymbol d|^2\boldsymbol d\|_2^2dt\le C.
\end{equation}

We now estimate the boundary value of the effective viscous flux.

\begin{lemma}\label{Lem 3.3}
It holds that
\begin{equation}\label{b13}
G(R,t)=\frac1{R^2}\left[
\frac{d}{dt}\int_0^R\rho v r^2dr
+2\int_0^RrG\,dr
-\int_0^R\rho(v^2+w^2)r\,dr\right].
\end{equation}
If \(H(t)=\int_0^tG(R,s)ds\), then
\begin{equation}\label{b14}
\sup_{t\le T}|H(t)|\le
\begin{cases}
C,&1\le\beta\le\gamma,\\
C(1+R_T^{\beta-\gamma}),&\beta>\gamma,
\end{cases}
\qquad R_T=1+\sup_{t\le T}\|\rho(t)\|_\infty.
\end{equation}
Along radial characteristics,
\begin{equation}\label{b15}
(\partial_t+v\partial_r)(\theta+\xi+H)+P-\overline P
=\int_r^R\frac{\rho(v^2-w^2)}{s}\,ds-h.
\end{equation}
\end{lemma}

\begin{proof}
Multiplying \eqref{a14}$_2$ by \(r^2\) and integrating over \((0,R)\),
we obtain
\[
\frac{d}{dt}\int_0^R\rho vr^2\,dr-\int_0^Rr\rho(v^2+w^2)\,dr
=R^2G(R,t)-2\int_0^RrG\,dr-\int_0^Rr^2h_r\,dr,
\]
and
\begin{equation}\label{b16}
\int_0^Rr^2h_r\,dr=\frac12[r^2|d_r|^2]_0^R=0.
\end{equation}
Thus we obtain \eqref{b13}. By \eqref{a1}$_1$, \eqref{a26}, and \eqref{a47}, we have
\begin{equation}\label{b17}
\left|\int_0^R\rho vr^2\,dr\right|\le C,
\qquad
\int_0^T\!\int_0^R\rho(v^2+w^2)r\,dr\,dt
\le C\int_0^T\|\nabla\boldsymbol u\|_2^2\,dt\le C.
\end{equation}
By \eqref{b8}, we have
\[
\int_\Omega G\,dx=\int_\Omega\rho^\beta
\operatorname{div}\boldsymbol u\,dx.
\]
Multiplying \eqref{a1}$_1$ by $\beta\rho^{\beta-1}$ for $\beta>1$ and by $1+\log\rho$ for $\beta=1$, and integrating over $\Omega$, we obtain
\begin{align}
\frac{d}{dt}\int_\Omega\rho^\beta\,dx
&=(1-\beta)\int_\Omega G\,dx,\qquad\beta>1,\label{b18}\\
\frac{d}{dt}\int_\Omega\rho\log\rho\,dx
&=-\int_\Omega G\,dx,\qquad\beta=1.\label{b19}
\end{align}
Integrating \eqref{b13} in time and using
\[
2\int_0^RrG\,dr=\frac1\pi\int_\Omega G\,dx,
\]
we infer
\[
|H(t)|\le C+\frac1{|\Omega|}
\begin{cases}
\displaystyle\left|\left[\int_\Omega\rho\log\rho\,dx\right]_0^t\right|,
&\beta=1,\\[4pt]
\displaystyle\frac1{\beta-1}
\left|\left[\int_\Omega\rho^\beta\,dx\right]_0^t\right|,&\beta>1.
\end{cases}
\]
Then \eqref{b14} follows from the inequalities
\[
\rho|\log\rho|\le C(1+\rho^\gamma),\qquad
\rho^\beta\le
\begin{cases}
1+\rho^\gamma, & 1<\beta\le\gamma,\\
R_T^{\beta-\gamma}\rho^\gamma, & \beta>\gamma.
\end{cases}
\]

Integrating \eqref{a14}$_2$ from \(R\) to \(r\) and using \(\xi_r=\rho v\) and \(v(R,t)=h(R,t)=0\), we have
\begin{equation}\label{b20}
(\partial_t+v\partial_r)\xi
=G(r,t)-G(R,t)-h(r,t)+\int_r^R\frac{\rho(v^2-w^2)}s\,ds.
\end{equation}
By \eqref{a1}$_1$ and \eqref{b8},
\[
(\partial_t+v\partial_r)\theta=-G-P+\overline P.
\]
This, together with \eqref{b20} and \(H'=G(R,t)\), gives \eqref{b15}.
\end{proof}

\begin{lemma}\label{Lem 3.4}
Let \(1\le\beta\le\gamma\). For every fixed \(k\ge1\),
\begin{equation}\label{b21}
\sup_{t\le T}\int_\Omega\rho^{\beta k\gamma+1}dx\le C_k.
\end{equation}
More precisely, choose a sufficiently large fixed constant \(M\), and set
\begin{equation}\label{b22}
f=(\theta+\xi+H-M)_+.
\end{equation}
Then
\begin{equation}\label{b23}
\sup_{t\le T}\int_\Omega\rho f^{k\gamma}dx
+\int_0^T\int_\Omega
\rho f^{k\gamma-1}(f^{\gamma/\beta}+1)dxdt\le C_k.
\end{equation}
\end{lemma}

\begin{proof}
Multiplying \eqref{b15} by \(\rho f^{k\gamma-1}\) and integrating
over \(\Omega\), we deduce from \eqref{a1}$_1$ that
\begin{equation}\label{b24}
\begin{aligned}
&\frac{1}{k\gamma}\frac{d}{dt}\int_\Omega\rho f^{k\gamma}\,dx
 +\int_\Omega\rho P f^{k\gamma-1}\,dx\\
&=\int_\Omega\rho f^{k\gamma-1}
 \left(\overline P+\int_r^R\frac{\rho(v^2-w^2)}{s}\,ds-h\right)dx\\
&\le \int_\Omega\rho f^{k\gamma-1}\int_r^R\frac{\rho v^2}{s}\,ds\,dx
 +C\int_\Omega\rho f^{k\gamma-1}\,dx\\
&\qquad+C\left(\int_0^R\frac{|d_s|^2}{s}\,ds\right)
 \left(1+\int_\Omega\rho f^{k\gamma}\,dx\right),
\end{aligned}
\end{equation}
where we have used \eqref{a47},
\(-\rho w^2\le0\), and
\[
\begin{aligned}
-h&\le\int_0^R\frac{|d_s|^2}{s}\,ds,\\
\int_\Omega\rho f^{k\gamma-1}\,dx
&\le \left(\int_\Omega\rho\,dx\right)^{1/(k\gamma)}
 \left(\int_\Omega\rho f^{k\gamma}\,dx\right)^{(k\gamma-1)/(k\gamma)}.
\end{aligned}
\]
By \eqref{a1}$_1$ and the chain rule,
\[
\begin{aligned}
&\rho f^{k\gamma-1}(\partial_t+v\partial_r)(\theta+\xi+H)=\frac{1}{k\gamma}
 \left[\partial_t(\rho f^{k\gamma})
 +\operatorname{div}(\rho\boldsymbol u f^{k\gamma})\right].
\end{aligned}
\]

Take
\[
M\ge\max\left\{1,2\sup_{0\le t\le T}|H(t)|\right\}.
\]
On \(\{f>0\}\), since \(\theta(\rho)\le C\rho^\beta\), we have
\[
f+M/2\le C\rho^\beta+|\xi|.
\]
Thus
\begin{equation}\label{b25}
\begin{aligned}
f^{\gamma/\beta}+(M/2)^{\gamma/\beta}
&\le(f+M/2)^{\gamma/\beta}\\
&\le(C\rho^\beta+|\xi|)^{\gamma/\beta}\\
&\le C\bigl(P+|\xi|^{\gamma/\beta}\bigr),
\end{aligned}
\end{equation}
with \(C\) independent of \(M\).

Since \(\int_r^R\rho v^2/s\,ds=0\) at \(r=R\) and its derivative is \(-\rho v^2/r\), by
Sobolev's inequality and Lemma~\ref{Lem 2.2},
\begin{equation}\label{b26}
\begin{aligned}
\left\|\int_r^R\frac{\rho v^2}{s}\,ds\right\|_{(\beta k\gamma+1)/\beta}
&\le C\left\|\frac{\rho v^2}{r}\right\|_{2(\beta k\gamma+1)/(\beta k\gamma+1+2\beta)}\\
&\le C\|\rho v\|_{(\beta k\gamma+1)/\beta}\left\|\frac vr\right\|_2\\
&\le C\|\rho\|_{\beta k\gamma+1}\|\operatorname{div}\boldsymbol u\|_2^2,
\end{aligned}
\end{equation}
where
\[
\frac{\beta k\gamma+1}{\beta}=k\gamma+\frac1\beta
\ge\gamma+\frac1\gamma>2.
\]
It follows that
\begin{equation}\label{b27}
\begin{aligned}
&\int_\Omega\rho f^{k\gamma-1}\int_r^R\frac{\rho v^2}{s}\,ds\,dx\\
&\quad\le
 \left(\int_\Omega\rho f^{k\gamma}\,dx\right)^{(k\gamma-1)/(k\gamma)}
 \|\rho\|_{\beta k\gamma+1}^{1/(k\gamma)}
 \left\|\int_r^R\frac{\rho v^2}{s}\,ds\right\|_{(\beta k\gamma+1)/\beta}\\
&\quad\le C
 \left(\int_\Omega\rho f^{k\gamma}\,dx\right)^{(k\gamma-1)/(k\gamma)}
 \|\rho\|_{\beta k\gamma+1}^{1+1/(k\gamma)}
 \|\operatorname{div}\boldsymbol u\|_2^2\\
&\quad\le C\left(1+\int_\Omega\rho f^{k\gamma}\,dx
 +\int_\Omega\rho^{\beta k\gamma+1}\,dx\right)
 \|\operatorname{div}\boldsymbol u\|_2^2,
\end{aligned}
\end{equation}
where we have used H\"older's and Young's inequalities with
\[
\frac{k\gamma-1}{k\gamma}
+\frac{1}{k\gamma(\beta k\gamma+1)}
+\frac{\beta}{\beta k\gamma+1}=1,
\qquad
\frac{1+1/(k\gamma)}{\beta k\gamma+1}\le\frac1{k\gamma}.
\]

We next estimate the \(|\xi|^{\gamma/\beta}\) term in \eqref{b25}.
If \(\gamma/\beta\le2\) and \(\gamma>2\), then
\[
\|\xi\|_\infty
\le C\|\rho v\|_\gamma
\le C\|\rho\|_\gamma\|v\|_\infty
\le C\|\operatorname{div}\boldsymbol u\|_2.
\]
If \(\gamma\le2\), choose \(0<\varepsilon<\beta k\gamma-1\). Sobolev's inequality
and interpolation give
\begin{equation}\label{b28}
\begin{aligned}
\|\xi\|_\infty^2
&\le C\|\rho v\|_{2+\varepsilon}^2\\
&\le C\|\rho\|_{2+\varepsilon}^2\|\operatorname{div}\boldsymbol u\|_2^2\\
&\le C\|\rho\|_{\beta k\gamma+1}^{
 \frac{2(\beta k\gamma+1)}{\beta k\gamma+1-\gamma}
 \left(1-\frac{\gamma}{2+\varepsilon}\right)}
 \|\operatorname{div}\boldsymbol u\|_2^2,
\end{aligned}
\end{equation}
where we have used \eqref{a47}. We may choose
\(\varepsilon\) sufficiently small that
\[
\frac{k\gamma-1}{k\gamma}
+\frac{2}{\beta k\gamma+1-\gamma}
 \left(1-\frac{\gamma}{2+\varepsilon}\right)\le1,
\]
since at \(\varepsilon=0\) the strict inequality follows from
\[
\beta k\gamma+1-\gamma-k\gamma(2-\gamma)
=k\gamma(\beta-1)+(k\gamma-1)(\gamma-1)>0.
\]
In these two subcases, \(|\xi|^{\gamma/\beta}\le 1+|\xi|^2\) gives
\[
\begin{aligned}
\int_\Omega\rho f^{k\gamma-1}|\xi|^{\gamma/\beta}\,dx
&\le \int_\Omega\rho f^{k\gamma-1}\,dx+C\left(\int_\Omega\rho f^{k\gamma}\,dx\right)^{(k\gamma-1)/(k\gamma)}
 \|\xi\|_\infty^2.
\end{aligned}
\]
By Young's inequality, the last term satisfies the first bound on
the right-hand side of \eqref{b31}.

If \(\gamma/\beta>2\), choose \(\varepsilon>0\) by
\begin{equation}\label{b29}
\frac1{2+\varepsilon}
=\frac{1-2\beta/\gamma}{2}+\frac{1+2\beta/\gamma}{2\gamma}.
\end{equation}
The right-hand side is in \((0,1/2)\) because \(1+2\beta/\gamma<2\beta\). Hence
\begin{equation}\label{b30}
\begin{aligned}
\|\xi\|_\infty
&\le C\|\rho v\|_{2+\varepsilon}\\
&\le C\|\sqrt\rho\,v\|_2^{1-2\beta/\gamma}
 \|\sqrt\rho\|_{2\gamma}^{1+2\beta/\gamma}
 \|v\|_\infty^{2\beta/\gamma}\\
&\le C\|\operatorname{div}\boldsymbol u\|_2^{2\beta/\gamma},
\end{aligned}
\end{equation}
where we have used H\"older's inequality and \eqref{a47}. Raising \eqref{b30} to the power
\(\gamma/\beta\) gives
\[
\|\xi\|_\infty^{\gamma/\beta}\le C\|\operatorname{div}\boldsymbol u\|_2^2.
\]
Thus, we have
\begin{equation}\label{b31}
\begin{aligned}
\int_\Omega\rho f^{k\gamma-1}|\xi|^{\gamma/\beta}\,dx
&\le C\left(1+\int_\Omega\rho f^{k\gamma}\,dx
 +\int_\Omega\rho^{\beta k\gamma+1}\,dx\right)
 \|\operatorname{div}\boldsymbol u\|_2^2\\
&\quad+C\int_\Omega\rho f^{k\gamma-1}\,dx.
\end{aligned}
\end{equation}

By \eqref{b25},
\[
\begin{aligned}
\int_\Omega\rho P f^{k\gamma-1}\,dx
&\ge c\int_\Omega\rho f^{k\gamma-1}
 \bigl(f^{\gamma/\beta}+(M/2)^{\gamma/\beta}\bigr)\,dx\\
&\quad-\int_\Omega\rho f^{k\gamma-1}|\xi|^{\gamma/\beta}\,dx.
\end{aligned}
\]
The coefficients of \(\int_\Omega\rho f^{k\gamma-1}\,dx\) in
\eqref{b24} and \eqref{b31} are independent of \(M\). Taking \(M\)
sufficiently large, the term with coefficient \(c(M/2)^{\gamma/\beta}\)
absorbs these terms and retains a positive multiple of
\(\int_\Omega\rho f^{k\gamma-1}\,dx\).

On \(\{\rho\ge2\}\), we have
\[
\rho^\beta/\beta\le\theta(\rho)\le f+|\xi|+|H|+M.
\]
Also, by Sobolev's inequality and \eqref{a47},
\begin{equation}\label{b32}
\begin{aligned}
\|\xi\|_{2(\beta k\gamma+1)}
&\le C\|\rho v\|_{2(\beta k\gamma+1)/(\beta k\gamma+2)}\\
&\le C\|\sqrt\rho\,v\|_2\|\sqrt\rho\|_{2(\beta k\gamma+1)}\\
&\le C\|\rho\|_{\beta k\gamma+1}^{1/2}.
\end{aligned}
\end{equation}
Consequently,
\begin{equation}\label{b33}
\begin{aligned}
\int_\Omega\rho^{\beta k\gamma+1}\,dx
&\le C+C\int_\Omega\rho f^{k\gamma}\,dx
 +C\int_\Omega\rho|\xi|^{k\gamma}\,dx\\
&\le C+C\int_\Omega\rho f^{k\gamma}\,dx
 +C\|\rho\|_{\beta k\gamma+1}\|\xi\|_{(\beta k\gamma+1)/\beta}^{k\gamma}\\
&\le C+C\int_\Omega\rho f^{k\gamma}\,dx
 +C\|\rho\|_{\beta k\gamma+1}^{1+k\gamma/2}\\
&\le C+C\int_\Omega\rho f^{k\gamma}\,dx
 +\frac12\int_\Omega\rho^{\beta k\gamma+1}\,dx,
\end{aligned}
\end{equation}
where we have used \eqref{b32} and
\[
\frac{\beta k\gamma+1}{\beta}\le2(\beta k\gamma+1),
\qquad 1+\frac{k\gamma}{2}<\beta k\gamma+1.
\] Here the constants may depend on the fixed
\(M\).

Substituting \eqref{b27}, \eqref{b31}, and \eqref{b33} into
\eqref{b24} and choosing \(M\) as above, we obtain
\begin{equation}\label{b34}
\begin{aligned}
&\frac{d}{dt}\int_\Omega\rho f^{k\gamma}\,dx
 +\int_\Omega\rho f^{k\gamma-1}\bigl(f^{\gamma/\beta}+1\bigr)\,dx\\
&\quad\le C\left(\|\operatorname{div}\boldsymbol u\|_2^2
 +\int_0^R\frac{|d_r|^2}{r}\,dr\right)
 \left(1+\int_\Omega\rho f^{k\gamma}\,dx\right).
\end{aligned}
\end{equation}
By \eqref{a47} and \eqref{b11}, the time integral of the coefficient on the right is bounded independently of $T$. Since \(\rho_0\in L^\infty\) and \(H(0)=0\), we have
\[
\|\xi(\cdot,0)\|_\infty\le R\|\rho_0\|_\infty\|v_0\|_\infty.
\]
Applying Gronwall's inequality to \eqref{b34} and integrating over
\((0,T)\), we obtain \eqref{b23}. Combining this with
\eqref{b33} gives \eqref{b21}. 
\end{proof}

By Lemma~\ref{Lem 3.4} for \(1\le\beta\le\gamma\), and by \eqref{a47} and \eqref{a1}$_1$ for \(\beta>\gamma\), there exists
\(\varepsilon>0\) such that
\begin{equation}\label{b35}
\begin{aligned}
\quad\left\|\frac{P-\overline P}{2\mu+\rho^\beta}\right\|_2
+\left\|\frac{P-\overline P}{\sqrt{2\mu+\rho^\beta}}\right\|_2+
\left\|\frac{P+1}{(2\mu+\rho^\beta)^{3/2}}\right\|_{2+\varepsilon}
+\left\|\frac{P+1}{2\mu+\rho^\beta}\right\|_{2+\varepsilon}
\le C.
\end{aligned}
\end{equation}
For \(\beta>\gamma\), the square of the second quotient has growth
\(2\gamma-\beta\le\gamma\), and the other quotients are bounded for
large density. For \(\rho\le1\), the bounds follow from \(\mu>0\).

Define
\begin{equation}\label{b36}
\begin{aligned}
A_1^2&=\int_\Omega\left(
\frac{G^2}{2\mu+\rho^\beta}+\mu\omega^2\right)dx+\|\Delta \boldsymbol d\|_2^2,\\
A_2^2&=\|\sqrt\rho\,\dot{\boldsymbol u}\|_2^2+\|\nabla\Delta \boldsymbol d\|_2^2,\\
A_3^2&=\int_\Omega\left(
(2\mu+\rho^\beta)(\operatorname{div}\boldsymbol u)^2+\mu\omega^2\right)dx.
\end{aligned}
\end{equation}
Using \eqref{b35} and the identity
\[
(2\mu+\rho^\beta)\operatorname{div}\boldsymbol u=G+P-\overline P,
\]
we obtain
\begin{equation}\label{b37}
\|\nabla \boldsymbol u\|_2^2\le C(1+A_1^2),
\qquad A_3^2\le C(1+A_1^2),
\qquad \|\nabla \boldsymbol u\|_2^2\le CA_3^2.
\end{equation}

The following logarithmic estimate will be used to bound the density.

\begin{lemma}\label{Lem 3.5}
For every \(\alpha\in(0,1)\),
\begin{equation}\label{b38}
\begin{gathered}
\sup_{t\le T}\log(e+A_1^2+A_3^2)
+\int_0^T\frac{A_2^2}{e+A_1^2}\,dt
\le C_\alpha R_T^{q_\alpha},\\
q_\alpha=\max\{1+\alpha\beta,(\beta-\gamma)_+-1\}.
\end{gathered}
\end{equation}
\end{lemma}

\begin{proof}
By \eqref{a1}$_1$, \eqref{a1}$_2$, and \eqref{b8}, we have
\begin{equation}\label{b39}
\rho\dot{\boldsymbol u}
=\nabla G+\mu\nabla^\perp\omega-(\nabla\boldsymbol d)^T\Delta\boldsymbol d,
\qquad \nabla^\perp\omega=(\partial_2\omega,-\partial_1\omega).
\end{equation}
Taking the radial and angular components, we obtain
\begin{equation}\label{b40}
G_r=\rho\dot{\boldsymbol u}\cdot\boldsymbol e_r
+d_r\cdot\left(d_{rr}+\frac{d_r}{r}\right),
\qquad
\mu\omega_r=\rho\dot{\boldsymbol u}\cdot\boldsymbol e_\theta.
\end{equation}
Since \(\overline\omega=0\) and
\[
\int_\Omega G\,dx=\int_\Omega\rho^\beta\operatorname{div}\boldsymbol u\,dx,
\]
we have
\[
\begin{aligned}
|\overline G|
&\le C\left\|\frac{\rho^\beta}{\sqrt{2\mu+\rho^\beta}}\right\|_2 A_3
 \le C\left(\int_\Omega\rho^\beta\,dx\right)^{1/2}A_3
 \le CR_T^{(\beta-\gamma)_+/2}A_3.
\end{aligned}
\]
Thus \eqref{b40} and Poincar\'e's inequality give
\begin{equation}\label{b41}
\begin{aligned}
\|G\|_{H^1}^2+\|\omega\|_{H^1}^2
&\le C\|\rho\dot{\boldsymbol u}\|_2^2
 +C\|\nabla\boldsymbol d\|_\infty^2\|\Delta\boldsymbol d\|_2^2
 +C|\overline G|^2\\
&\le CR_TA_2^2
 +C\|\nabla\boldsymbol d\|_\infty^2\|\Delta\boldsymbol d\|_2^2
 +CR_T^{(\beta-\gamma)_+}A_3^2.
\end{aligned}
\end{equation}

Multiplying \eqref{b39} by \(\dot{\boldsymbol u}\) and integrating
by parts over \(\Omega\), we deduce from
\(\dot{\boldsymbol u}=0\) on \(\partial\Omega\) that
\[
\begin{aligned}
\|\sqrt\rho\,\dot{\boldsymbol u}\|_2^2
&=-\int_\Omega G\operatorname{div}\dot{\boldsymbol u}\,dx
 -\mu\int_\Omega\omega(\partial_2\dot u_1-\partial_1\dot u_2)\,dx
 +\int_\Omega S:\nabla\dot{\boldsymbol u}\,dx.
\end{aligned}
\]
Using
\[
\begin{aligned}
\operatorname{div}\dot{\boldsymbol u}
&=(\partial_t+\boldsymbol u\cdot\nabla)\operatorname{div}\boldsymbol u
 +(\operatorname{div}\boldsymbol u)^2-2\det(\nabla\boldsymbol u),\\
\partial_2\dot u_1-\partial_1\dot u_2
&=(\partial_t+\boldsymbol u\cdot\nabla)\omega+\omega\operatorname{div}\boldsymbol u,\\
(2\mu+\rho^\beta)(\partial_t+\boldsymbol u\cdot\nabla)
                  \operatorname{div}\boldsymbol u&=(\partial_t+\boldsymbol u\cdot\nabla)G
 -\gamma P\operatorname{div}\boldsymbol u-\overline P'
 +\beta\rho^\beta(\operatorname{div}\boldsymbol u)^2,\\
\overline P'&=-(\gamma-1)\overline{P\operatorname{div}\boldsymbol u},
\end{aligned}
\]
together with
\[
\begin{aligned}
&-\int_\Omega\frac{G}{2\mu+\rho^\beta}
 (\partial_t+\boldsymbol u\cdot\nabla)G\,dx\\
&\quad=-\frac12\frac{d}{dt}\int_\Omega\frac{G^2}{2\mu+\rho^\beta}\,dx
 +\frac12\int_\Omega\frac{2\mu+(1+\beta)\rho^\beta}{(2\mu+\rho^\beta)^2}
 G^2\operatorname{div}\boldsymbol u\,dx,
\end{aligned}
\]
we find
\begin{align}
&\frac12\frac{d}{dt}\int_\Omega
 \left(\frac{G^2}{2\mu+\rho^\beta}+\mu\omega^2\right)dx
 +\|\sqrt\rho\,\dot{\boldsymbol u}\|_2^2\notag\\*
&=\frac12\int_\Omega
 \frac{2\mu+(1-\beta)\rho^\beta}{(2\mu+\rho^\beta)^2}
 G^2\operatorname{div}\boldsymbol u\,dx\notag\\
&\quad-\int_\Omega\frac{\beta\rho^\beta(P-\overline P)}
 {(2\mu+\rho^\beta)^2}G\operatorname{div}\boldsymbol u\,dx
 +\gamma\int_\Omega\frac{P}{2\mu+\rho^\beta}
 G\operatorname{div}\boldsymbol u\,dx\notag\\
&\quad-\frac{\gamma-1}{|\Omega|}
 \left(\int_\Omega\frac{G}{2\mu+\rho^\beta}\,dx\right)
 \left(\int_\Omega P\operatorname{div}\boldsymbol u\,dx\right)\notag\\
&\quad-\int_\Omega G(\operatorname{div}\boldsymbol u)^2\,dx
 +2\int_\Omega G\det(\nabla\boldsymbol u)\,dx\notag\\
&\quad-\frac{\mu}{2}\int_\Omega\omega^2\operatorname{div}\boldsymbol u\,dx
 +\int_\Omega S:\nabla\dot{\boldsymbol u}\,dx\notag\\*
&=\sum_{i=1}^7 I_i+\int_\Omega S:\nabla\dot{\boldsymbol u}\,dx,
\label{b42}
\end{align}
where \(I_1,\ldots,I_7\) denote the seven terms preceding the elastic
integral, in the order displayed.

By interpolation,
\begin{equation}\label{b44}
\left\|\frac{G}{\sqrt{2\mu+\rho^\beta}}\right\|_4^2
\le C\left\|\frac{G}{\sqrt{2\mu+\rho^\beta}}\right\|_2^{1-\alpha}
\|G\|_{2(1+\alpha)/\alpha}^{1+\alpha}
\le C_\alpha R_T^{\alpha\beta/2}A_1\|G\|_{H^1}
\end{equation}
By \eqref{a47}, \eqref{b35}, and Sobolev's inequality, we have
\[
\begin{aligned}
&\left\|\frac{P-\overline P}{2\mu+\rho^\beta}\right\|_{2+\varepsilon}
 +\left\|\frac{P}{2\mu+\rho^\beta}\right\|_{2+\varepsilon}
 +\left\|\frac{P}{\sqrt{2\mu+\rho^\beta}}\right\|_2\le C,\\
&\|G\|_{\frac{2(2+\varepsilon)}{\varepsilon}}
 \le C_\varepsilon\|G\|_{H^1}.
\end{aligned}
\]
We now estimate $I_1,\ldots,I_7$ separately. Since
\[
|2\mu+(1-\beta)\rho^\beta|\le C_\beta(2\mu+\rho^\beta),
\]
we have
\[
\begin{aligned}
|I_1|
&\le C\left\|\frac{G}{\sqrt{2\mu+\rho^\beta}}\right\|_4^2
 \|\operatorname{div}\boldsymbol u\|_2\le C_\alpha R_T^{\alpha\beta/2}A_1A_3\|G\|_{H^1}.
\end{aligned}
\]
Since $\rho^\beta/(2\mu+\rho^\beta)\le1$, H\"older's inequality gives
\[
\begin{aligned}
|I_2|
&\le C\left\|\frac{P-\overline P}{2\mu+\rho^\beta}\right\|_{2+\varepsilon}
 \|G\|_{\frac{2(2+\varepsilon)}{\varepsilon}}
 \|\operatorname{div}\boldsymbol u\|_2\le CA_3\|G\|_{H^1}.
\end{aligned}
\]
Similarly,
\[
\begin{aligned}
|I_3|
&\le C\left\|\frac{P}{2\mu+\rho^\beta}\right\|_{2+\varepsilon}
 \|G\|_{\frac{2(2+\varepsilon)}{\varepsilon}}
 \|\operatorname{div}\boldsymbol u\|_2\le CA_3\|G\|_{H^1}.
\end{aligned}
\]
By the Cauchy--Schwarz inequality,
\[
\begin{aligned}
|I_4|
&\le C\|G\|_2
 \left|\int_\Omega P\operatorname{div}\boldsymbol u\,dx\right|\le C\|G\|_{H^1}
 \left\|\frac{P}{\sqrt{2\mu+\rho^\beta}}\right\|_2 A_3
 \le CA_3\|G\|_{H^1}.
\end{aligned}
\]
By \eqref{b8}, we have
\[
\begin{aligned}
|I_5|
&\le \left\|\frac{G}{\sqrt{2\mu+\rho^\beta}}\right\|_4^2
 \|\operatorname{div}\boldsymbol u\|_2\\
&\quad+\left\|\frac{P-\overline P}{2\mu+\rho^\beta}\right\|_{2+\varepsilon}
 \|G\|_{\frac{2(2+\varepsilon)}{\varepsilon}}
 \|\operatorname{div}\boldsymbol u\|_2\\
&\le C_\alpha R_T^{\alpha\beta/2}A_1A_3\|G\|_{H^1}
 +CA_3\|G\|_{H^1}.
\end{aligned}
\]
By \eqref{a6} and integration by parts,
\begin{equation}\label{b45}
I_6=4\pi\int_0^R G(vv_r+ww_r)\,dr
=-2\pi\int_0^R G_r(v^2+w^2)\,dr.
\end{equation}
By Lemma~\ref{Lem 2.2} and \eqref{b37},
\[
\begin{aligned}
|I_6|
&\le C\|\nabla G\|_2\|\boldsymbol u\|_\infty
 \left\|\frac{(v,w)}r\right\|_2\\
&\le C(1+A_1)A_3\|G\|_{H^1}.
\end{aligned}
\]
Finally, the two-dimensional Gagliardo--Nirenberg inequality gives
\[
\begin{aligned}
|I_7|
&\le C\|\omega\|_4^2\|\operatorname{div}\boldsymbol u\|_2\\
&\le C\|\omega\|_2\|\omega\|_{H^1}A_3
 \le CA_1A_3\|\omega\|_{H^1}.
\end{aligned}
\]
Combining these estimates and using \eqref{b41} and Young's inequality, we obtain
\begin{align}
\left|\sum_{i=1}^7I_i\right|
&\le C_\alpha R_T^{\alpha\beta/2}A_1A_3\|G\|_{H^1}
+CA_3\|G\|_{H^1}+CA_1A_3\|\omega\|_{H^1}\label{b43}\\
&\le\eta A_2^2+C\|\nabla\boldsymbol d\|_\infty^2\|\Delta\boldsymbol d\|_2^2
+C_{\alpha,\eta}R_T^{q_\alpha}(1+A_1^2)A_3^2,\label{b46}
\end{align}
for \(0<\eta\le1\).

Set
\[
\mathcal I=\int_\Omega S:\nabla\boldsymbol u\,dx.
\]
By \eqref{a1}$_3$,
\[
\begin{aligned}
(\partial_t+\boldsymbol u\cdot\nabla)\partial_i\boldsymbol d
&=\partial_i\Delta\boldsymbol d
 +\partial_i(|\nabla\boldsymbol d|^2\boldsymbol d)
 -\partial_i u_k\,\partial_k\boldsymbol d,\\
\partial_j\boldsymbol d\cdot\partial_i(|\nabla\boldsymbol d|^2\boldsymbol d)
&=|\nabla\boldsymbol d|^2\partial_i\boldsymbol d\cdot\partial_j\boldsymbol d.
\end{aligned}
\]
Differentiating \(\mathcal I\) and using \(\boldsymbol u=0\) on
\(\partial\Omega\), we have
\[
\begin{aligned}
\int_\Omega S:\nabla\dot{\boldsymbol u}\,dx-\mathcal I'
={}&\int_\Omega S_{ij}\partial_i u_k\,\partial_k u_j\,dx-\int_\Omega\left[(\partial_t+\boldsymbol u\cdot\nabla)S_{ij}
 +(\operatorname{div}\boldsymbol u)S_{ij}\right]\partial_i u_j\,dx,
\end{aligned}
\]
where repeated indices are summed. Consequently, by \eqref{b5} and
Young's inequality,
\begin{align}
&\left|\int_\Omega S:\nabla\dot{\boldsymbol u}\,dx-\mathcal I'\right|\notag\\*
&\quad\le C\int_\Omega\bigl(
 |\nabla\boldsymbol d|\,|\nabla\Delta\boldsymbol d|\,|\nabla\boldsymbol u|
 +|\nabla\boldsymbol d|^4|\nabla\boldsymbol u|
 +|\nabla\boldsymbol d|^2|\nabla\boldsymbol u|^2\bigr)\,dx\label{b48}\\
&\quad\le \eta\|\nabla\Delta\boldsymbol d\|_2^2
 +C_\eta\|\nabla\boldsymbol d\|_\infty^2\|\nabla\boldsymbol u\|_2^2
 +C\|\nabla\boldsymbol d\|_\infty^2
     \|\nabla\boldsymbol d\|_4^2\|\nabla\boldsymbol u\|_2\notag\\
&\quad\le \eta\|\nabla\Delta\boldsymbol d\|_2^2
 +C_\eta\|\nabla\boldsymbol d\|_\infty^2(1+\|\nabla\boldsymbol u\|_2^2).
\label{b47}
\end{align}

Taking the gradient of \eqref{a1}$_3$ and testing by
\(-\nabla\Delta\boldsymbol d\), we use \(\partial_n\boldsymbol d_t=0\),
\eqref{a26}, \eqref{b4}, and \eqref{b5} to obtain
\begin{equation}\label{b49}
\begin{aligned}
\frac12\frac{d}{dt}\|\Delta\boldsymbol d\|_2^2
+\frac12\|\nabla\Delta\boldsymbol d\|_2^2
&\le C\bigl(\|\nabla\boldsymbol u\|_2^2+\|\nabla\boldsymbol d\|_\infty^2\bigr)
\|\Delta\boldsymbol d\|_2^2\\
&\quad+C\|\nabla\boldsymbol d\|_\infty^2(1+\|\nabla\boldsymbol u\|_2^2).
\end{aligned}
\end{equation}

By \eqref{b5} and \eqref{b37},
\begin{equation}\label{c1}
|\mathcal I|
\le C\|\nabla\boldsymbol d\|_4^2\|\nabla\boldsymbol u\|_2
\le C(1+A_1^2)^{1/2}\le\frac18 A_1^2+C.
\end{equation}
For sufficiently large \(C_0\), set
\begin{equation}\label{c2}
\mathcal V=C_0+\frac12 A_1^2-\mathcal I,
\qquad c(e+A_1^2)\le\mathcal V\le C(e+A_1^2).
\end{equation}
Adding \eqref{b42} and \eqref{b49}, substituting \eqref{b46} and \eqref{b47},
and taking \(\eta\) sufficiently small, we obtain
\begin{equation}\label{c3}
\begin{aligned}
\mathcal V'+A_2^2
&\le C_\alpha R_T^{q_\alpha}(1+A_1^2)A_3^2\\
&\quad+C\bigl(\|\nabla\boldsymbol u\|_2^2+\|\nabla\boldsymbol d\|_\infty^2\bigr)
       \|\Delta\boldsymbol d\|_2^2
 +C\|\nabla\boldsymbol d\|_\infty^2(1+\|\nabla\boldsymbol u\|_2^2)\\
&\le C_\alpha\bigl(R_T^{q_\alpha}A_3^2
                   +\|\nabla\boldsymbol d\|_\infty^2\bigr)\mathcal V,
\end{aligned}
\end{equation}
where we have used \eqref{b37} and \eqref{c2}.

By \eqref{b8}, \eqref{b35}, and the initial conditions,
we have
\[
A_1(0)^2+\mathcal V(0)\le C.
\]
Dividing \eqref{c3}
by \(\mathcal V\) and integrating, we obtain
\[
\begin{aligned}
\log\mathcal V(t)+\int_0^t\frac{A_2^2}{\mathcal V}\,ds
&\le\log\mathcal V(0)+C_\alpha R_T^{q_\alpha}\int_0^t A_3^2\,ds
 +C_\alpha\int_0^t\|\nabla\boldsymbol d\|_\infty^2\,ds\\
&\le C_\alpha R_T^{q_\alpha},
\end{aligned}
\]
by \eqref{a47} and \eqref{b2}. The equivalence \eqref{c2} and
\(A_3^2\le C(1+A_1^2)\) give \eqref{b38}.
\end{proof}

\section{Upper bound of the density for \texorpdfstring{\(\beta>1\)}{beta > 1}}\label{time-independent-upper-bound-for-the-density}
In this section, we establish a uniform upper bound of the density
for \(\beta>1\). Let \(P_s=\rho_s^\gamma\).
For smooth positive-density solutions, Lemma~\ref{Lem 3.1} gives
the following bounds, independently of the final time and the
positive density lower bound:
\[
\overline P(t)\le\rho_s^\gamma+
\frac{\gamma-1}{|\Omega|}E(0),\qquad
\int_0^T\left(A_3^2+\|\Delta \boldsymbol d+|\nabla \boldsymbol d|^2\boldsymbol d\|_2^2\right)dt\le E(0).
\]

\begin{proposition}\label{Prop 4.1}
If \(\beta>1\), then
\begin{equation}\label{c4}
\sup_{0\le t\le T}\|\rho(t)\|_\infty\le C.
\end{equation}
\end{proposition}

\begin{proof}
Since \(\xi_r=\rho v\) and \(\xi|_{\partial\Omega}=0\), Lemmas~\ref{Lem 2.2}
and~\ref{Lem 3.1} give
\begin{equation}\label{n4}
\begin{aligned}
\|\nabla\xi\|_2^2
&=\int_\Omega\rho^2v^2\,dx
 \le\|\rho\|_\infty\int_\Omega\rho|\boldsymbol u|^2\,dx
 \le CR_T,\\
\|\nabla\xi\|_4
&=\|\rho v\|_4
 \le CR_T\|\boldsymbol u\|_\infty
 \le CR_TA_3,\\
\|\xi\|_2
&\le C\|\nabla\xi\|_{2\gamma/(\gamma+1)}
 \le C\|\sqrt\rho\,v\|_2\|\sqrt\rho\|_{2\gamma}
 \le C.
\end{aligned}
\end{equation}
For \(0<\ell<R\), splitting the radial integral and applying H\"older's
inequality yields
\[
\begin{aligned}
\|\xi\|_\infty
&\le\int_0^\ell|\rho v|\,ds+\int_\ell^R|\rho v|\,ds\\
&\le\left(\int_0^\ell|\rho v|^4s\,ds\right)^{1/4}
    \left(\int_0^\ell s^{-1/3}\,ds\right)^{3/4}+\left(\int_\ell^R|\rho v|^2s\,ds\right)^{1/2}
       \left(\int_\ell^R\frac{ds}{s}\right)^{1/2}\\
&\le C\ell^{1/2}\|\nabla\xi\|_4
 +C\bigl(\log(R/\ell)\bigr)^{1/2}\|\nabla\xi\|_2.
\end{aligned}
\]
Taking
\[
\ell=\frac{R}{(e+\|\nabla\xi\|_4)^2}
\]
and using \eqref{n4} and Lemma~\ref{Lem 3.5}, we obtain
\begin{equation}\label{c5}
\begin{aligned}
\|\xi\|_\infty
&\le C+C\|\nabla\xi\|_2\log^{1/2}(e+\|\nabla\xi\|_4)\\
&\le C+CR_T^{1/2}\log^{1/2}(e+CR_TA_3)\\
&\le C_\alpha R_T^{(1+q_\alpha)/2}
 =C_\alpha R_T^{\max\{1+\alpha\beta/2,\,(\beta-\gamma)_+/2\}},
\end{aligned}
\end{equation}
where we have used
\begin{equation}\label{n5}
\begin{aligned}
\log(e+CR_TA_3)
&\le C+\log R_T+C\log(e+A_1^2+A_3^2)\\
&\le C_\alpha R_T^{q_\alpha},
\qquad q_\alpha=\max\{1+\alpha\beta,\,(\beta-\gamma)_+-1\}.
\end{aligned}
\end{equation}

Along a radial characteristic \(r'(t)=v(r(t),t)\), \eqref{b15} gives
\begin{equation}\label{n6}
\begin{aligned}
\frac{d}{dt}\theta(\rho(r(t),t))
&=-\rho^\gamma(r(t),t)
 -\frac{d}{dt}\bigl[\xi(r(t),t)+H(t)\bigr]\\
&\quad+\overline P(t)
 +\int_{r(t)}^R\frac{\rho(s,t)(v^2(s,t)-w^2(s,t))}{s}\,ds
 -h(r(t),t)\\
&=-\rho^\gamma(r(t),t)+b'(t).
\end{aligned}
\end{equation}
For \(0\le t_1<t_2\le T\), integrating the expression for \(b'\) gives
\begin{align}
b(t_2)-b(t_1)
&=-[\xi(r(\tau),\tau)+H(\tau)]_{\tau=t_1}^{\tau=t_2}\notag\\*
&\quad+\int_{t_1}^{t_2}\left[\overline P(\tau)
 +\int_{r(\tau)}^R\frac{\rho(v^2-w^2)}{s}\,ds
 -h(r(\tau),\tau)\right]d\tau\notag\\
&\le 2\sup_{t\le T}\|\xi(t)\|_\infty+2\sup_{t\le T}|H(t)|
 +\int_{t_1}^{t_2}\!\!\int_{r(\tau)}^R
             \frac{\rho(v^2+w^2)}{s}\,ds\,d\tau\notag\\*
&\quad-\int_{t_1}^{t_2}h(r(\tau),\tau)\,d\tau+C(t_2-t_1)\notag\\
&\le C_\alpha\left(
 1+R_T^{\max\{1+\alpha\beta/2,\,(\beta-\gamma)_+/2\}}
 +R_T+R_T^{(\beta-\gamma)_+}\right)+C(t_2-t_1),
\label{c6}
\end{align}
where we used \eqref{c5}, \eqref{b14}, and \eqref{a47}. By \eqref{a27} and \eqref{a47}, we have
\begin{equation}\label{c7}
\begin{aligned}
\int_{t_1}^{t_2}\!\!\int_{r(\tau)}^R
 \frac{\rho(v^2+w^2)}{s}\,ds\,d\tau
&\le \frac{R_T}{2\pi}\int_{t_1}^{t_2}
             \left\|\frac{(v,w)}{r}\right\|_2^2\,d\tau\\
&\le CR_T\int_0^T\|\nabla\boldsymbol u\|_2^2\,d\tau
 \le CR_T.
\end{aligned}
\end{equation}
By \eqref{b10}, \eqref{a50}, and \eqref{a47}, we have
\begin{equation}\label{n7}
\begin{aligned}
-\int_{t_1}^{t_2}h(r(\tau),\tau)\,d\tau
&\le \int_0^T\!\!\int_0^R\frac{|d_s|^2}{s}\,ds\,d\tau\\
&\le \frac1{2\pi}\int_0^T
 \|\Delta\boldsymbol d+|\nabla\boldsymbol d|^2\boldsymbol d\|_2^2\,d\tau
 \le C.
\end{aligned}
\end{equation}

By \eqref{c6}, the threshold in Lemma~\ref{Lem 2.6} is independent of \(R_T\).
Applying Lemma~\ref{Lem 2.6} to \eqref{n6} with
\[
y=\theta(\rho),\qquad g(y)=-[\theta^{-1}(y)]^\gamma,
\]
and using
\[
\rho^\beta\le1+\beta[\theta(\rho)]_+,\qquad
\theta(\rho_0)\le\theta(\|\rho_0\|_\infty),
\]
we obtain
\begin{equation}\label{c8}
\begin{aligned}
R_T^\beta
&\le C\left(1+\sup_{0\le t\le T}\|\rho(t)\|_\infty^\beta\right)\\
&\le C\left(1+\sup_{0\le t\le T}
                   \|[\theta(\rho(t))]_+\|_\infty\right)\\
&\le C_\alpha\left(
 1+R_T^{\max\{1+\alpha\beta/2,\,(\beta-\gamma)_+/2\}}
 +R_T+R_T^{(\beta-\gamma)_+}\right).
\end{aligned}
\end{equation}
Choose
\[
0<\alpha<\min\left\{1,\frac{2(\beta-1)}{\beta}\right\}.
\]
Then
\begin{equation}\label{c9}
1+\frac{\alpha\beta}{2}<\beta,\qquad
1<\beta,\qquad
(\beta-\gamma)_+<\beta,\qquad
\frac{(\beta-\gamma)_+}{2}<\beta.
\end{equation}
By Young's inequality, \eqref{c8} gives
\[
R_T^\beta\le\frac12 R_T^\beta+C,
\]
which yields \eqref{c4}.
\end{proof}

\section{Upper bound of the density for \texorpdfstring{\(\beta=1\)}{beta = 1}}\label{sec:density-bound-beta-one}

We now consider \(\beta=1\), with \(R_T\) and \(P_s\) as in
Section~\ref{time-independent-upper-bound-for-the-density}. By
\eqref{b15} and Lemma~\ref{Lem 3.2}, estimates \eqref{n6} and \eqref{n7}
remain valid. We first control the large-density region.

\begin{lemma}\label{Lem 4.2}
Let \(\beta=1\). For each fixed \(\ell\ge2\), there exist
\(L_\ell>1\) and \(C_\ell>0\) such that
\begin{equation}\label{c10}
\int_0^T\int_\Omega(\rho-L_\ell)_+^\ell\,dx\,dt\le C_\ell.
\end{equation}
\end{lemma}

\begin{proof}
Choose \(k\ge1\) with \(k\gamma\ge\max\{3,\ell+1\}\). By
Lemma~\ref{Lem 3.4},
\begin{equation}\label{n8}
\sup_{0\le t\le T}\int_\Omega\rho^{k\gamma+1}\,dx
+\int_0^T\!\!\int_\Omega\rho f^{k\gamma-1}(f^\gamma+1)\,dx\,dt
\le C_k.
\end{equation}
By Lemma~\ref{Lem 3.3}, we can choose
\[
L\ge\max\left\{2,M+\sup_{t\le T}|H(t)|\right\}
\]
independently of \(T\).
By \eqref{b8} with \(\beta=1\) and \eqref{b22}, we have
\begin{equation}\label{c11}
(\rho-L)_+\le f+|\xi|\qquad\text{in }\Omega\times(0,T).
\end{equation}
Moreover, Sobolev's and H\"older's inequalities, \eqref{a47},
\eqref{n8}, and Lemma~\ref{Lem 2.2} give
\begin{equation}\label{c13}
\begin{aligned}
\|\xi\|_{2k\gamma}
&\le C_k\|\nabla\xi\|_{2k\gamma/(k\gamma+1)}
 =C_k\|\rho v\|_{2k\gamma/(k\gamma+1)}\\
& \le C_k\|\sqrt\rho\,v\|_2\|\sqrt\rho\|_{2k\gamma}\le C_k,\\
\|\xi\|_\infty
&\le C\|\rho v\|_4
 \le C\|\rho\|_4\|v\|_\infty
 \le C_k\|\nabla\boldsymbol u\|_2,\\
\int_\Omega\rho|\xi|^{k\gamma-1}\,dx
&\le\|\xi\|_\infty^2\int_\Omega\rho|\xi|^{k\gamma-3}\,dx
 \le C_k\|\nabla\boldsymbol u\|_2^2.
\end{aligned}
\end{equation}
Here the last line uses
\(|\xi|^{k\gamma-3}\le1+|\xi|^{k\gamma}\); when \(k\gamma=3\), the
corresponding integral is the total mass. Combining
\eqref{n8}, \eqref{c11}, and \eqref{c13}, we obtain
\begin{equation}\label{n10}
\begin{aligned}
\int_0^T\!\!\int_\Omega\rho(\rho-L)_+^{k\gamma-1}\,dx\,dt
&\le C_k\int_0^T\!\!\int_\Omega
 \rho\bigl(f^{k\gamma-1}+|\xi|^{k\gamma-1}\bigr)\,dx\,dt\\
&\le C_k\left(1+\int_0^T\|\nabla\boldsymbol u\|_2^2\,dt\right)
\le C_k.
\end{aligned}
\end{equation}
Taking \(L_\ell=2L\), we have, on \(\{\rho>2L\}\),
\((\rho-L)\ge1\) and \(k\gamma-1\ge\ell\), so that
\[
(\rho-2L)_+^\ell\le\rho(\rho-L)_+^{k\gamma-1}.
\]
Thus \eqref{n10} proves \eqref{c10}.
\end{proof}

We next estimate the pressure fluctuation.

\begin{lemma}\label{Lem 4.3}
Let \(\beta=1\). Then
\begin{equation}\label{c14}
\int_0^T\int_\Omega(1+\rho^{\gamma-1})(\rho-\rho_s)^2\,dx\,dt\le C,
\end{equation}
and
\begin{equation}\label{c15}
\int_0^T\bigl(\|P-P_s\|_2^2+\|P-P_s\|_4^4\bigr)\,dt\le C.
\end{equation}
\end{lemma}

\begin{proof}
Fix
\[
L\ge\max\{1,\rho_s,L_{2(\gamma+1)/(\gamma-1)},L_{4\gamma}\},
\]
where the constants are given by Lemma~\ref{Lem 4.2}. Testing \eqref{a1}$_2$ by
\(\mathcal B(\rho-\rho_s)\) gives
\begin{equation}\label{c16}
\begin{aligned}
\int_\Omega(P-P_s)(\rho-\rho_s)\,dx
={}&\frac{d}{dt}\int_\Omega\rho\boldsymbol u\cdot
 \mathcal B(\rho-\rho_s)\,dx
-\int_\Omega\rho\boldsymbol u\cdot\mathcal B(\rho_t)\,dx\\
&-\int_\Omega\rho\boldsymbol u\otimes\boldsymbol u:
 \nabla\mathcal B(\rho-\rho_s)\,dx
+\mu\int_\Omega\nabla\boldsymbol u:
 \nabla\mathcal B(\rho-\rho_s)\,dx\\
&+\int_\Omega(\mu+\rho)(\operatorname{div}\boldsymbol u)
 (\rho-\rho_s)\,dx
-\int_\Omega S:\nabla\mathcal B(\rho-\rho_s)\,dx.
\end{aligned}
\end{equation}
Since \(\mathcal B\) is time independent and
\[
\rho_t=-\operatorname{div}(\rho\boldsymbol u),\qquad
\|\mathcal B(\rho_t)\|_2\le C\|\rho\boldsymbol u\|_2,
\]
\eqref{a47} and Lemmas~\ref{Lem 2.2}, \ref{Lem 2.5}, and \ref{Lem 3.4} imply
\begin{equation}\label{n11}
\begin{aligned}
\left|\int_\Omega\rho\boldsymbol u\cdot
 \mathcal B(\rho-\rho_s)\,dx\right|&\le C,\\
\left|\int_\Omega\rho\boldsymbol u\cdot\mathcal B(\rho_t)\,dx\right|
+\left|\int_\Omega\rho\boldsymbol u\otimes\boldsymbol u:
 \nabla\mathcal B(\rho-\rho_s)\,dx\right|
&\le C\|\nabla\boldsymbol u\|_2^2.
\end{aligned}
\end{equation}
By Young's inequality and the boundedness of \(\mathcal B\),
\begin{equation}\label{c18}
\begin{aligned}
&\quad \mu\left|\int_\Omega\nabla\boldsymbol u:
 \nabla\mathcal B(\rho-\rho_s)\,dx\right|
+\left|\int_\Omega S:\nabla\mathcal B(\rho-\rho_s)\,dx\right|\\
&\le 2\varepsilon\|\rho-\rho_s\|_2^2
 +C_\varepsilon\bigl(\|\nabla\boldsymbol u\|_2^2
 +\|\nabla\boldsymbol d\|_4^4\bigr),
 \end{aligned}
\end{equation}
and 
\begin{equation}\label{c'18}
\begin{aligned}
&\quad \left|\int_\Omega(\mu+\rho)(\operatorname{div}\boldsymbol u)
 (\rho-\rho_s)\,dx\right|\\
&\le\varepsilon\bigl(\|\rho-\rho_s\|_2^2
 +\|\rho-\rho_s\|_{\gamma+1}^{\gamma+1}\bigr)
 +C_{\varepsilon,L}\|\nabla\boldsymbol u\|_2^2\\
&\quad+C_\varepsilon\int_\Omega
 (\rho-L)_+^{2(\gamma+1)/(\gamma-1)}\,dx.
\end{aligned}
\end{equation}
Here the second line follows by writing
\(\rho\le L+(\rho-L)_+\) and applying H\"older's inequality with
exponents \(2(\gamma+1)/(\gamma-1)\), \(2\), and \(\gamma+1\).
Since \(\rho_s>0\), monotonicity of the pressure yields
\begin{equation}\label{c19}
(P-P_s)(\rho-\rho_s)
\ge c(1+\rho^{\gamma-1})(\rho-\rho_s)^2,
\end{equation}
which also controls \(|\rho-\rho_s|^{\gamma+1}\). Substituting
\eqref{n11}, \eqref{c18}, and \eqref{c19} into \eqref{c16}, and choosing
\(\varepsilon\) sufficiently small, gives
\begin{equation}\label{n12}
\begin{aligned}
&\quad \int_\Omega(1+\rho^{\gamma-1})(\rho-\rho_s)^2\,dx\\
&\le{}\frac{d}{dt}\int_\Omega\rho\boldsymbol u\cdot
 \mathcal B(\rho-\rho_s)\,dx+C\left(\|\nabla\boldsymbol u\|_2^2+\|\nabla\boldsymbol d\|_4^4
+\int_\Omega(\rho-L)_+^{2(\gamma+1)/(\gamma-1)}\,dx\right).
\end{aligned}
\end{equation}
Integrating in time and using \eqref{n11}, \eqref{a47}, and
Lemmas~\ref{Lem 3.2} and \ref{Lem 4.2} proves \eqref{c14}. Moreover,
by the mean value theorem on \([0,2L]\) and $\rho\le2(\rho-L)$ for $\rho>2L$, we have
\[
|P-P_s|^2+|P-P_s|^4
\le C_L|\rho-\rho_s|^2+C(\rho-L)_+^{4\gamma}.
\]
Integration, followed by \eqref{c14} and Lemma~\ref{Lem 4.2}, proves
\eqref{c15}.
\end{proof}

We now derive a higher-order velocity estimate.

\begin{lemma}\label{Lem 4.4}
Let \(\beta=1\). There exists \(c_0\in(0,1/2]\), depending only on
\(\mu\), such that, with \(\delta=c_0R_T^{-1/2}\),
\begin{equation}\label{c20}
\sup_{0\le t\le T}\int_\Omega\rho|\boldsymbol u|^{2+\delta}\,dx\le C,
\end{equation}
where \(C\) is uniform as \(\delta\to0\).
\end{lemma}

\begin{proof}
Fix \(T\), so that \(\delta\) is constant in time.
Testing \eqref{a1}$_2$ by
\((2+\delta)|\boldsymbol u|^\delta\boldsymbol u\), using \eqref{a1}$_1$ and
\[
\int_\Omega P_s\operatorname{div}(|\boldsymbol u|^\delta
\boldsymbol u)\,dx=0,
\]
and discarding the nonnegative shear term, we obtain
\begin{equation}\label{c22}
\begin{aligned}
\frac{d}{dt}\int_\Omega\rho|\boldsymbol u|^{2+\delta}\,dx
&+(2+\delta)\int_\Omega|\boldsymbol u|^\delta
 \bigl[\mu|\nabla\boldsymbol u|^2
 +(\mu+\rho)(\operatorname{div}\boldsymbol u)^2\bigr]\,dx\\
&\le (2+\delta)\delta\int_\Omega(\mu+\rho)|\boldsymbol u|^\delta
 |\operatorname{div}\boldsymbol u|\,|\nabla\boldsymbol u|\,dx\\
&\quad+C\int_\Omega|\boldsymbol u|^\delta
 \bigl(|P-P_s|+|\nabla\boldsymbol d|^2\bigr)
 |\nabla\boldsymbol u|\,dx,\\
\frac{d}{dt}\int_\Omega\rho|\boldsymbol u|^{2+\delta}\,dx
&+\mu\int_\Omega|\boldsymbol u|^\delta|\nabla\boldsymbol u|^2\,dx\\
&\le C\int_\Omega|\boldsymbol u|^\delta
 \bigl(|P-P_s|^2+|\nabla\boldsymbol d|^4\bigr)\,dx.
\end{aligned}
\end{equation}
Choose
\[
c_0\le\min\left\{1/2,\sqrt{\mu/[2(\mu+1)]}\right\}.
\]
Then
\[
\delta^2(\mu+\rho)\le c_0^2(\mu+1)\le\mu/2,
\]
so the mixed term can be absorbed. Young's inequality handles the last
integral in the first line. The test is admissible since
\[
|\nabla(|\boldsymbol u|^\delta\boldsymbol u)|
\le(1+\delta)|\boldsymbol u|^\delta|\nabla\boldsymbol u|,
\]
with the products extended continuously at \(\boldsymbol u=0\).

By H\"older's and Young's inequalities,
\begin{align*}
\int_\Omega|\boldsymbol u|^\delta|P-P_s|^2\,dx
&\le\|\boldsymbol u\|_2^\delta\|P-P_s\|_{4/(2-\delta)}^2\\
&\le C\bigl(\|\boldsymbol u\|_2^2+\|P-P_s\|_2^2
+\|P-P_s\|_4^4\bigr),
\end{align*}
since \(2<4/(2-\delta)\le8/3\). Integrating \eqref{c22} and using
\eqref{c15} and \eqref{a47}, we obtain
\begin{equation}\label{c23}
\int_\Omega\rho|\boldsymbol u|^{2+\delta}\,dx
\le C+\int_\Omega\rho_0|\boldsymbol u_0|^{2+\delta}\,dx
+C\int_0^T\!\!\int_\Omega
 |\boldsymbol u|^\delta|\nabla\boldsymbol d|^4\,dx\,dt.
\end{equation}
It remains to bound the last two terms of \eqref{c23}. By \eqref{b2}, \eqref{b5}, \eqref{a26}, \eqref{a47}, and Sobolev's inequality, we have
\begin{equation}\label{c24}
\begin{aligned}
\int_0^T\!\!\int_\Omega|\boldsymbol u|^\delta|\nabla\boldsymbol d|^4\,dx\,dt
&\le\int_0^T\|\nabla\boldsymbol d\|_4^4\,dt
+\sup_{t\le T}\|\nabla\boldsymbol d(t)\|_4^4
 \int_0^T\|\boldsymbol u\|_\infty^2\,dt\le C,\\
\int_\Omega\rho_0|\boldsymbol u_0|^{2+\delta}\,dx
&\le\|\rho_0\|_\infty
 \bigl(\|\boldsymbol u_0\|_2^2+\|\boldsymbol u_0\|_{5/2}^{5/2}\bigr)
\le C.
\end{aligned}
\end{equation}
Here we used \(2+\delta\le5/2\). Thus \eqref{c23} and \eqref{c24} give \eqref{c20},
with \(C\) independent of \(T\), \(R_T\), and \(\delta\to0\).
\end{proof}

\begin{proposition}\label{Prop 4.5}
If \(\beta=1\), then
\begin{equation}\label{c25}
\sup_{0\le t\le T}\|\rho(t)\|_\infty\le C.
\end{equation}
\end{proposition}

\begin{proof}
Fix \(T\) and take \(\delta\) as in Lemma~\ref{Lem 4.4}.
By H\"older's inequality, Lemma~\ref{Lem 4.4}, and \(|v|\le|\boldsymbol u|\),
\begin{equation}\label{c26}
\begin{aligned}
\|\xi\|_\infty
&\le\int_0^R\rho|v|\,ds\\
&\le\left(\int_0^R\rho|v|^{2+\delta}s\,ds\right)^{1/(2+\delta)}
 \left(\int_0^R\rho s^{-1/(1+\delta)}\,ds\right)^{(1+\delta)/(2+\delta)}\\
&\le C R_T^{(1+\delta)/(2+\delta)}
 \delta^{-(1+\delta)/(2+\delta)}
 \le C R_T^{3(1+\delta)/(2(2+\delta))}
 \le C R_T^{9/10}.
\end{aligned}
\end{equation}
Fix \(t\in(0,T]\). By \eqref{n6}, \eqref{b14}, \eqref{a47}, \eqref{a27}, and \eqref{b11}, for
\(0\le t_1<t_2\le t\), we have
\begin{equation}\label{c27}
\begin{aligned}
b(t_2)-b(t_1)
&\le 2\sup_{\tau\le T}\bigl(\|\xi(\tau)\|_\infty+|H(\tau)|\bigr)
 +C(t_2-t_1)\\
&\quad+C\int_{t_1}^{t_2}\|\rho(\tau)\|_\infty
 \|\nabla\boldsymbol u(\tau)\|_2^2\,d\tau
 +C\int_0^T\!\!\int_0^R\frac{|d_s|^2}{s}\,ds\,d\tau\\
&\le C(1+R_T^{9/10})
 +C\int_0^t\|\rho(\tau)\|_\infty
 \|\nabla\boldsymbol u(\tau)\|_2^2\,d\tau
 +C(t_2-t_1).
\end{aligned}
\end{equation}
Apply Lemma~\ref{Lem 2.6} on each subinterval of \([0,t]\), with
\[
y=\theta(\rho),\qquad g(y)=-[\theta^{-1}(y)]^\gamma,
\]
and
\[
N_0(t)=C(1+R_T^{9/10})
+C\int_0^t\|\rho(\tau)\|_\infty\|\nabla\boldsymbol u(\tau)\|_2^2\,d\tau,
\qquad N_1=C.
\]
Using \(\rho\le1+[\theta(\rho)]_+\), the initial upper bound for
\(\theta(\rho_0)\), and Gronwall's inequality, we obtain
\begin{equation}\label{c28}
\begin{aligned}
\|\rho(t)\|_\infty
&\le1+\|[\theta(\rho(t))]_+\|_\infty
 \le C+N_0(t)\\
&\le C(1+R_T^{9/10})
 +C\int_0^t\|\rho(\tau)\|_\infty
 \|\nabla\boldsymbol u(\tau)\|_2^2\,d\tau\\
&\le C(1+R_T^{9/10})
 \exp\left(C\int_0^t\|\nabla\boldsymbol u(\tau)\|_2^2\,d\tau\right)
 \le C(1+R_T^{9/10}),
\end{aligned}
\end{equation}
where the last inequality follows from \eqref{a47}. Taking the
supremum over \(0\le t\le T\) and using Young's inequality gives
\[
R_T\le C(1+R_T^{9/10})\le \frac12R_T+C,
\]
which proves \eqref{c25}.
The constant is independent of \(T\) and of any positive lower bound
for \(\rho\).
\end{proof}

\section{Higher-order estimates}\label{higher-order-estimates-with-swirl}

\subsection{Uniform bounds and pressure estimates}

Propositions~\ref{Prop 4.1} and~\ref{Prop 4.5} give \(0\le\rho\le\rho^*\)
for every \(\beta\ge1\), where \(\rho^*\) depends only on the quantities listed in
Theorem~\ref{Thm 1.1} for \(C\). Since \(R_T\le1+\rho^*\), Lemma~\ref{Lem 3.5} yields
\begin{equation}\label{c29}
0\le\rho\le\rho^*,\qquad
\sup_{0\le t\le T}A_1^2(t)+\int_0^T A_2^2(t)\,dt\le C.
\end{equation}

We next establish the pressure estimate needed for exponential decay.

\begin{lemma}\label{lem:relative-energy-equivalence}
Let \(\beta\ge1\), assume \eqref{c29}, and let \(E(t)\) be the relative
energy defined in Theorem~\ref{thm:exponential-decay}. Then
\begin{equation}\label{eq:relative-energy-equivalence}
\begin{aligned}
c\big(\|\sqrt\rho\,\boldsymbol u\|_2^2+\|\rho-\rho_s\|_2^2+\|\nabla \boldsymbol d\|_2^2\big)
\le E(t)\\
\le C\big(\|\sqrt\rho\,\boldsymbol u\|_2^2+\|\rho-\rho_s\|_2^2+\|\nabla \boldsymbol d\|_2^2\big).
\end{aligned}
\end{equation}
Here \(c,C>0\) are independent of \(T\) and of a positive density lower
bound.
\end{lemma}

\begin{proof}
Since the quotient of the relative internal energy by \((\rho-\rho_s)^2\)
extends to a positive continuous function on \([0,\rho^*]\),
\[
c(\rho-\rho_s)^2\le\frac{\rho^\gamma-\rho_s^\gamma-\gamma\rho_s^{\gamma-1}(\rho-\rho_s)}{\gamma-1}\le C(\rho-\rho_s)^2.
\]
which gives \eqref{eq:relative-energy-equivalence}. By Lemmas~\ref{Lem 2.5}
and~\ref{Lem 3.2} and Poincar\'e's inequality, we also have
\begin{align}
\left|\int_\Omega\rho\boldsymbol u\cdot\mathcal B(\rho-\rho_s)\,dx\right|
&\le C\|\sqrt\rho\,\boldsymbol u\|_2\|\rho-\rho_s\|_2
\le CE(t), \label{eq:cross-relative-energy}\\
E(t)&\le C\left(\|\rho-\rho_s\|_2^2+\|\nabla\boldsymbol u\|_2^2
+\|\Delta\boldsymbol d+|\nabla\boldsymbol d|^2\boldsymbol d\|_2^2\right),
\label{eq:energy-dissipation-coercivity}
\end{align}
which completed the proof of Lemma \ref{lem:relative-energy-equivalence}.
\end{proof}

To obtain the density dissipation, \eqref{c16}, \eqref{c19}, \eqref{a41},
\eqref{a26}, the uniform density bound, and Young's inequality give
\begin{equation}\label{eq:pointwise-pressure-compensation}
\begin{aligned}
\frac{d}{dt}\int_\Omega\rho\boldsymbol u\cdot\mathcal B(\rho-\rho_s)\,dx
\ge{}&c\|\rho-\rho_s\|_2^2
-C\|\nabla\boldsymbol u\|_2^2
-C\|\nabla\boldsymbol u\|_2\|\rho-\rho_s\|_2\\
&-\left|\int_\Omega S:\nabla\mathcal B(\rho-\rho_s)\,dx\right|\\
\ge{}&(c-\varepsilon)\|\rho-\rho_s\|_2^2
-C_\varepsilon\|\nabla\boldsymbol u\|_2^2
-C\|\nabla\boldsymbol d\|_4^2\|\rho-\rho_s\|_2\\
\ge{}&(c-2\varepsilon)\|\rho-\rho_s\|_2^2
-C_\varepsilon\left(\|\nabla\boldsymbol u\|_2^2
+E(0)\|\Delta\boldsymbol d+|\nabla\boldsymbol d|^2\boldsymbol d\|_2^2\right)\\
\ge{}&c\|\rho-\rho_s\|_2^2
-C\left(\|\nabla\boldsymbol u\|_2^2
+\|\Delta\boldsymbol d+|\nabla\boldsymbol d|^2\boldsymbol d\|_2^2\right),
\end{aligned}
\end{equation}
Here the third line follows from Lemma~\ref{Lem 3.2}.

\subsection{Estimates of the derivatives}

Throughout this subsection, we use \eqref{c29} and set
\(\sigma(t)=\min\{1,t\}\).
By radial symmetry and the Cauchy--Schwarz inequality,
\[
 |\nabla\boldsymbol d|^2
 =\left|\frac1r\int_0^r s\Delta\boldsymbol d(s,t)\,ds\right|^2
 \le\frac12\int_0^r s|\Delta\boldsymbol d(s,t)|^2\,ds
 \le\frac1{4\pi}\|\Delta\boldsymbol d\|_2^2.
\]
This, \eqref{c29}, and Section~\ref{sec:energy-and-effective-flux} yield
\begin{align}
&\sup_{0\le t\le T}\left(\|\boldsymbol{u}\|_{H^1}^2+\|\boldsymbol{u}\|_\infty^2
+\|\nabla\boldsymbol{d}\|_{H^1}^2+\|\nabla\boldsymbol{d}\|_\infty^2+\|G\|_2^2+\|\omega\|_2^2\right)\le C,\notag\\*
&\int_0^T\mathcal K(t)\,dt\le C,\qquad
\mathcal K=\|\nabla\boldsymbol{u}\|_2^2+\|\sqrt\rho\,\dot{\boldsymbol{u}}\|_2^2
+\|\nabla^2\boldsymbol{d}\|_{H^1}^2+\|\Delta\boldsymbol{d}+|\nabla\boldsymbol{d}|^2\boldsymbol{d}\|_2^2.
\label{n20} 
\end{align}
In what follows, the constants may depend on the finite time \(T\),
but remain independent of a positive density lower bound.

To extend the solution and pass to the limit as the initial density approaches vacuum, we need estimates for $\nabla\rho$ and the higher derivatives of $\boldsymbol u$ and $\boldsymbol d$. We first derive time-weighted estimates so that no bound on the initial acceleration is required.

\begin{lemma}\label{Lem 5.1}
Let \((\rho,\boldsymbol u,\boldsymbol d)\) be a smooth solution satisfying
\eqref{c29} and \eqref{n20}. For \(1<p<\infty\),
\begin{align}
\mu\|\nabla\omega\|_p&\le\|\rho\dot{\boldsymbol u}\|_p,\qquad
\|\omega\|_{H^1}\le C\|\sqrt\rho\,\dot{\boldsymbol u}\|_2,\qquad
\|\omega\|_4^4\le C\|\sqrt\rho\,\dot{\boldsymbol u}\|_2^2.
\label{n21}
\end{align}
Moreover, for every finite \(T>0\),
\begin{align}
&\sup_{0\le t\le T}\sigma(t)
\left(\|\sqrt\rho\,\dot{\boldsymbol u}\|_2^2
+\|\nabla\boldsymbol d_t\|_2^2+\|\nabla^3\boldsymbol d\|_2^2
+\|\omega\|_{H^1}^2\right)\notag\\*
&\qquad+\int_0^T\sigma(t)
\left(\|\nabla\dot{\boldsymbol u}\|_2^2
+\|\nabla^2\boldsymbol d_t\|_2^2\right)\,dt\le C(T),
\label{n22}
\end{align}
\begin{align}
\sup_{0\le t\le T}\sigma(t)
\left(\|\nabla\boldsymbol u\|_p^2+\|\nabla^2\boldsymbol d\|_p^2\right)
&\le C(T,p),\qquad 1\le p<\infty.
\label{n23}
\end{align}
\end{lemma}
\begin{proof}
By \eqref{b40}, $\overline\omega=0$, Poincar\'e's inequality,
and \eqref{n20},
\begin{equation}\label{n24}
\begin{aligned}
 \mu\|\nabla\omega\|_p&\le\|\rho\dot{\boldsymbol u}\|_p,\\
 \|\omega\|_{H^1}^2+\|\omega\|_4^4
 &\le C(1+\|\omega\|_2^2)\|\nabla\omega\|_2^2
 \le C\|\sqrt\rho\,\dot{\boldsymbol u}\|_2^2.
\end{aligned}
\end{equation}
Thus \eqref{n21} follows. Similarly, by \eqref{b40}, \eqref{a33},
\eqref{b8} and the Gagliardo--Nirenberg inequality,
\begin{equation}\label{n25}
\begin{aligned}
 \|G\|_{H^1}^2+\|\nabla\boldsymbol u\|_4^4
 &\le C(1+\|\nabla G\|_2^2+\|G\|_4^4+\|\omega\|_4^4)\\
 &\le C(1+\|\nabla G\|_2^2+\|\nabla\omega\|_2^2)\\
 &\le C\left(1+\|\sqrt\rho\,\dot{\boldsymbol u}\|_2^2
 +\|\nabla^2\boldsymbol d\|_2^2\right).
\end{aligned}
\end{equation}

Applying $\partial_t+\operatorname{div}(\boldsymbol u\,\cdot)$
to \eqref{a1}$_2$ 
and testing by $\dot u_i$, we obtain
\begin{equation}\label{n29}
\begin{aligned}
 &\quad\frac12\frac{d}{dt}\|\sqrt\rho\,\dot{\boldsymbol u}\|_2^2
 +\mu\|\nabla\dot{\boldsymbol u}\|_2^2
 +\int_\Omega(\mu+\rho^\beta)(\operatorname{div}\dot{\boldsymbol u})^2\,dx\\
 &=-\int_\Omega\partial_j\dot u_i
 \Bigl\{\mu\bigl[(\operatorname{div}\boldsymbol u)
 (\partial_j u_i+\partial_i u_j)
 -(\partial_j u_k)(\partial_k u_i)
 -(\partial_i u_k)(\partial_k u_j)\\
 &\quad
 -(\partial_k u_j)(\partial_k u_i+\partial_i u_k)\bigr]
 -(\rho^\beta\operatorname{div}\boldsymbol u-P)\partial_i u_j\\
 &\quad
 +\bigl[(1-\beta)\rho^\beta(\operatorname{div}\boldsymbol u)^2
 -\rho^\beta(\partial_k u_\ell)(\partial_\ell u_k)
 +(\gamma-1)P\operatorname{div}\boldsymbol u\bigr]\delta_{ij}
 \Bigr\}\,dx\\
 &\quad+\int_\Omega\partial_j\dot u_i
 \bigl[\partial_t S_{ij}+\partial_k(u_kS_{ij})
 -(\partial_k u_j)S_{ik}\bigr]\,dx\\
 &\le C\|\nabla\dot{\boldsymbol u}\|_2
 \bigl(\|\nabla\boldsymbol u\|_4^2+\|\nabla\boldsymbol u\|_2\bigr)
 +|\mathcal R_d|,
\end{aligned}
\end{equation}
where $\mathcal R_d$ denotes the last integral.
Here $\dot{\boldsymbol u}|_{\partial\Omega}=0$, and repeated indices
are summed. By \eqref{a2} and \eqref{n20},
\begin{equation}\label{n31}
\begin{aligned}
 |\mathcal R_d|
 &\le C\int_\Omega|\nabla\dot{\boldsymbol u}|
 \left[|\nabla\boldsymbol d|
 |\nabla(\boldsymbol d_t+\boldsymbol u\cdot\nabla\boldsymbol d)|
 +|\nabla\boldsymbol u||\nabla\boldsymbol d|^2\right]dx\\
 &\le C\|\nabla\dot{\boldsymbol u}\|_2
 \left(\|\nabla\boldsymbol d_t\|_2
 +\|\nabla^2\boldsymbol d\|_2+\|\nabla\boldsymbol u\|_2\right)\\
 &\le\varepsilon\|\nabla\dot{\boldsymbol u}\|_2^2
 +C_\varepsilon\left(\|\nabla\boldsymbol d_t\|_2^2
 +\|\nabla^2\boldsymbol d\|_2^2+\|\nabla\boldsymbol u\|_2^2\right).
\end{aligned}
\end{equation}
By \eqref{a1}$_3$, \eqref{n20}, and \eqref{a35}, we have
\begin{equation}\label{n33}
\begin{aligned}
 \|\nabla\boldsymbol d_t-\nabla\Delta\boldsymbol d\|_2
 &\le C\bigl(\|\nabla\boldsymbol u\|_2+\|\nabla^2\boldsymbol d\|_2\bigr),\\
 \|\nabla\boldsymbol d_t\|_2
 &\le C\bigl(\|\nabla^3\boldsymbol d\|_2
 +\|\nabla^2\boldsymbol d\|_2+\|\nabla\boldsymbol u\|_2\bigr),\\
 \|\nabla^3\boldsymbol d\|_2
 &\le C\bigl(\|\nabla\boldsymbol d_t\|_2
 +\|\nabla^2\boldsymbol d\|_2+\|\nabla\boldsymbol u\|_2\bigr).
\end{aligned}
\end{equation}
Substituting \eqref{n25}, \eqref{n31} and \eqref{n33} into \eqref{n29}
and absorbing the small terms, we get
\begin{equation}\label{n32}
 \frac{d}{dt}\|\sqrt\rho\,\dot{\boldsymbol u}\|_2^2
 +c\|\nabla\dot{\boldsymbol u}\|_2^2
 \le C\left(1+\|\sqrt\rho\,\dot{\boldsymbol u}\|_2^2
 +\|\nabla^2\boldsymbol d\|_{H^1}^2+\|\nabla\boldsymbol u\|_2^2\right).
\end{equation}
Multiplying \eqref{n32} by $\sigma$ and integrating, we use $\sigma(0)=0$, $0\le\sigma'\le1$ a.e., and \eqref{n20} to obtain
\begin{equation}\label{n34}
 \sup_{t\le T}\sigma(t)\|\sqrt\rho\,\dot{\boldsymbol u}(t)\|_2^2
 +\int_0^T\sigma\|\nabla\dot{\boldsymbol u}\|_2^2\,dt\le C(T).
\end{equation}

Differentiating \eqref{a1}$_3$ with respect to $t$, multiplying by
$-\Delta\boldsymbol d_t$, and using integration by parts,
\eqref{n20}, and Neumann regularity, we obtain
\begin{equation}\label{n36}
\begin{aligned}
 &\quad\frac12\frac{d}{dt}\|\nabla\boldsymbol d_t\|_2^2
 +\|\Delta\boldsymbol d_t\|_2^2\\
 &=\int_\Omega\left[\boldsymbol u\cdot\nabla\boldsymbol d_t
 +\boldsymbol u_t\cdot\nabla\boldsymbol d
 -2(\nabla\boldsymbol d:\nabla\boldsymbol d_t)\boldsymbol d
 -|\nabla\boldsymbol d|^2\boldsymbol d_t\right]\cdot\Delta\boldsymbol d_t\,dx\\
 &\le C\left(\|\nabla\boldsymbol d_t\|_2
 +\|\boldsymbol d_t\|_2+\|\nabla\dot{\boldsymbol u}\|_2
 +\|\nabla\boldsymbol u\|_2\right)\|\Delta\boldsymbol d_t\|_2\\
 &\le \frac12\|\Delta\boldsymbol d_t\|_2^2
 +C\left(\|\nabla\boldsymbol d_t\|_2^2+\|\boldsymbol d_t\|_2^2
 +\|\nabla\dot{\boldsymbol u}\|_2^2+\|\nabla\boldsymbol u\|_2^2\right).
\end{aligned}
\end{equation}
Here we have used Poincar\'e's inequality and
\[
\boldsymbol u_t=\dot{\boldsymbol u}-\boldsymbol u\cdot\nabla\boldsymbol u.
\] Moreover,
\[
 \|\boldsymbol d_t\|_2^2
 \le C\left(\|\Delta\boldsymbol d+|\nabla\boldsymbol d|^2\boldsymbol d\|_2^2
 +\|\nabla\boldsymbol u\|_2^2\right).
\]
Multiplying \eqref{n36} by $\sigma$ and using
\eqref{n20}, \eqref{n33}, \eqref{n34} and Neumann regularity, we get
\begin{equation}\label{n38}
 \sup_{t\le T}\sigma(t)\|\nabla\boldsymbol d_t(t)\|_2^2
 +\int_0^T\sigma\|\nabla^2\boldsymbol d_t\|_2^2\,dt\le C(T).
\end{equation}
For solutions smooth only on $(0,T]$, \eqref{n20} and \eqref{n33}
imply the existence of $s_j\rightarrow0$ such that
\[
 \sigma(s_j)\left(\|\sqrt{\rho(s_j)}\,\dot{\boldsymbol u}(s_j)\|_2^2
 +\|\nabla\boldsymbol d_t(s_j)\|_2^2\right)\to0.
\]
Integrating on $[s_j,t]$ and passing to the limit justifies
\eqref{n34} and \eqref{n38} without initial acceleration compatibility.
Together with \eqref{n24} and \eqref{n33}, these imply \eqref{n22}.

Finally, by \eqref{a33}, Sobolev embedding, \eqref{n20},
\eqref{n24} and \eqref{n25}, for $2\le p<\infty$,
\[
\begin{aligned}
 \|\nabla\boldsymbol u\|_p^2+\|\nabla^2\boldsymbol d\|_p^2
 &\le C_p\left(1+\|G\|_{H^1}^2+\|\omega\|_{H^1}^2
 +\|\nabla^2\boldsymbol d\|_{H^1}^2\right)\\
 &\le C_p\left(1+\|\sqrt\rho\,\dot{\boldsymbol u}\|_2^2
 +\|\nabla^2\boldsymbol d\|_{H^1}^2\right).
\end{aligned}
\]
Multiplying by $\sigma$ and using \eqref{n22} gives \eqref{n23};
the case $1\le p<2$ follows by H\"older's inequality.
\end{proof}

To estimate $\nabla\rho$ by \eqref{a1}$_1$, we next establish the time integrability of $\|\nabla\boldsymbol u\|_\infty$ and $\|\nabla G\|_q$.

\begin{lemma}\label{Lem 5.2}
Let \(q\) and \(s\) be as in Theorem~\ref{Thm 1.1}. Then, for every finite \(T>0\),
\begin{align}
&\int_0^T\Bigl(\|\rho\dot{\boldsymbol u}\|_q^s
+\|\nabla G\|_q^s+\|\nabla\omega\|_q^s
+\|G\|_\infty^s+\|\omega\|_\infty^s\Bigr)\,dt\notag\\*
&\quad+\int_0^Tt\Bigl(\|\rho\dot{\boldsymbol u}\|_q^2
+\|\nabla G\|_q^2+\|\nabla\omega\|_q^2
+\|G\|_\infty^2+\|\omega\|_\infty^2
+\|\dot{\boldsymbol u}\|_{H^1}^2\Bigr)\,dt\notag\\*
&\quad+\int_0^T\|\nabla\boldsymbol u\|_\infty^s\,dt\le C(T,q).
\label{n42}
\end{align}
\end{lemma}
\begin{proof}
Let
\[
\vartheta=\frac{2(q-1)}{q^2-2},\qquad
\frac1q=\frac{\vartheta}{2}+\frac{1-\vartheta}{q^2}.
\] Interpolation with respect to
$\rho\,dx$, Sobolev embedding and Poincar\'e's inequality give
\begin{equation}\label{n43}
 \|\rho\dot{\boldsymbol u}\|_q
 \le C_q\|\sqrt\rho\,\dot{\boldsymbol u}\|_2^\vartheta
 \|\nabla\dot{\boldsymbol u}\|_2^{1-\vartheta}.
\end{equation}
By \eqref{n22} and Young's inequality,
\[
\begin{aligned}
 \|\rho\dot{\boldsymbol u}\|_q^s
 &\le C(T,q)\sigma^{-\vartheta s/2}
 \|\nabla\dot{\boldsymbol u}\|_2^{(1-\vartheta)s}\\
 &\le\sigma\|\nabla\dot{\boldsymbol u}\|_2^2
 +C(T,q)\sigma^{-s/[2-(1-\vartheta)s]},
\end{aligned}
\]
where
\[
\frac{s}{2-(1-\vartheta)s}=1-\frac{2}{q(q-1)(q+2)}<1.
\]
Integrating and using \eqref{n43}, \eqref{n20}, \eqref{n22}
and H\"older's inequality, we obtain
\begin{equation}\label{n45}
 \int_0^T\left(\|\rho\dot{\boldsymbol u}\|_q^s
 +\sigma\|\rho\dot{\boldsymbol u}\|_q^2\right)dt\le C(T,q).
\end{equation}
By \eqref{b40}, \eqref{n20}, Gagliardo--Nirenberg interpolation,
Poincar\'e's inequality and $W^{1,q}\hookrightarrow L^\infty$,
\begin{equation}\label{n46}
\begin{aligned}
 &\|\nabla G\|_q+\|\nabla\omega\|_q+\|G\|_\infty+\|\omega\|_\infty\\
 &\quad\le C_q(1+\|\nabla G\|_q+\|\nabla\omega\|_q)\\
 &\quad\le C_q\left(1+\|\rho\dot{\boldsymbol u}\|_q
 +\|\nabla^3\boldsymbol d\|_2^{1-2/q}\right).
\end{aligned}
\end{equation}
Since $(1-2/q)s<2$ and $2(1-2/q)<2$, \eqref{n20} and \eqref{n45} yield
\begin{equation}\label{n47}
\begin{aligned}
 &\int_0^T\left(\|\nabla G\|_q^s+\|\nabla\omega\|_q^s
 +\|G\|_\infty^s+\|\omega\|_\infty^s\right)dt\\
 &\quad+\int_0^T\sigma\left(\|\nabla G\|_q^2+\|\nabla\omega\|_q^2
 +\|G\|_\infty^2+\|\omega\|_\infty^2\right)dt\le C(T,q).
\end{aligned}
\end{equation}
By \eqref{a6} and \eqref{a13}, we have
\[
 \frac{v(r)}r=\frac1{r^2}\int_0^r\tau\operatorname{div}\boldsymbol u(\tau)\,d\tau,
 \qquad
 \frac{w(r)}r=\frac1{r^2}\int_0^r\tau\omega(\tau)\,d\tau
\]
Thus, by \eqref{a28} and \eqref{b8},
\begin{equation}\label{n49}
 \|\nabla\boldsymbol u\|_\infty
 \le2\bigl(\|\operatorname{div}\boldsymbol u\|_\infty+\|\omega\|_\infty\bigr)
 \le C(1+\|G\|_\infty+\|\omega\|_\infty).
\end{equation}
Thus \eqref{n42} follows from \eqref{n45}, \eqref{n47}, \eqref{n49},
\eqref{n22}, Poincar\'e's inequality and $t\le\max\{1,T\}\sigma(t)$.
\end{proof}

Finally, we derive the estimates of the density gradient and the
higher spatial derivatives.

\begin{lemma}\label{Lem 5.3}
For \(q\) and \(s\) as in Theorem~\ref{Thm 1.1} and every finite \(T>0\),
\begin{align}
&\sup_{0\le t\le T}\left[\|\nabla\rho\|_q+\|\rho_t\|_2
+t\left(\|\nabla^2\boldsymbol u\|_2^2+\|\nabla\boldsymbol d_t\|_2^2
+\|\nabla^3\boldsymbol d\|_2^2\right)\right]\notag\\*
&\quad+\int_0^T\left(\|\nabla^2\boldsymbol u\|_q^s
+\|\nabla^3\boldsymbol d\|_q^s\right)\,dt\notag\\*
&\quad+\int_0^Tt\left(\|\boldsymbol u_t\|_{H^1}^2
+\|\nabla^2\boldsymbol d_t\|_2^2
+\|\nabla^2\boldsymbol u\|_q^2+\|\nabla^3\boldsymbol d\|_q^2\right)\,dt
\le C(T,q).
\label{n51}
\end{align}
\end{lemma}
\begin{proof}
Differentiating \eqref{a1}$_1$ and \eqref{b8},
and using \eqref{n49}, we obtain
\begin{equation}\label{n52}
 \frac{d}{dt}\|\nabla\rho\|_q
 \le C(1+\|G\|_\infty+\|\omega\|_\infty)\|\nabla\rho\|_q
 +C\|\nabla G\|_q.
\end{equation}
By \eqref{n42} and Gronwall's inequality,
\begin{equation}\label{n55}
 \sup_{t\le T}\|\nabla\rho(t)\|_q\le C(T,q).
\end{equation}
By \eqref{a33}, \eqref{b8} and \eqref{n55},
\[
\begin{aligned}
 \|\nabla^2\boldsymbol u\|_q
 &\le C_q\left(\|\nabla G\|_q+\|\nabla\omega\|_q
 +(1+\|\operatorname{div}\boldsymbol u\|_\infty)\|\nabla\rho\|_q\right)\\
 &\le C(T,q)(1+\|\nabla G\|_q+\|\nabla\omega\|_q+\|G\|_\infty).
\end{aligned}
\]
Hence \eqref{n42} gives
\begin{equation}\label{n56}
 \int_0^T\left(\|\nabla^2\boldsymbol u\|_q^s
 +t\|\nabla^2\boldsymbol u\|_q^2\right)dt\le C(T,q).
\end{equation}
Similarly, by \eqref{a33}, \eqref{n24}, \eqref{n25}, \eqref{n55}
and $H^1\hookrightarrow L^{2q/(q-2)}$,
\begin{equation}\label{n57}
\begin{aligned}
 \|\nabla^2\boldsymbol u\|_2
 &\le C\left(\|\nabla G\|_2+\|\nabla\omega\|_2
 +(1+\|\operatorname{div}\boldsymbol u\|_{2q/(q-2)})\|\nabla\rho\|_q\right)\\
 &\le C(T,q)(1+\|G\|_{H^1}+\|\nabla\omega\|_2)\\
 &\le C(T,q)(1+\|\sqrt\rho\,\dot{\boldsymbol u}\|_2).
\end{aligned}
\end{equation}
Here \eqref{n20} is used to bound $\|\nabla^2\boldsymbol d\|_2$.
By \eqref{n20} and \eqref{n22},
\begin{equation}\label{eq:velocity-H2-time-bound}
 \sup_{t\le T}t\|\nabla^2\boldsymbol u(t)\|_2^2
 +\int_0^T\|\boldsymbol u\|_{H^2}^2\,dt\le C(T,q).
\end{equation}
Using
\[
\boldsymbol u_t=\dot{\boldsymbol u}-\boldsymbol u\cdot\nabla\boldsymbol u,
\]
\eqref{n20}, \eqref{n22}, \eqref{n25} and \eqref{eq:velocity-H2-time-bound}, we obtain
\begin{equation}\label{n58}
\begin{aligned}
 \int_0^Tt\|\boldsymbol u_t\|_{H^1}^2\,dt
 &\le C\int_0^Tt\left(\|\nabla\dot{\boldsymbol u}\|_2^2
 +\|\nabla\boldsymbol u\|_2^2+\|\nabla\boldsymbol u\|_4^4
 +\|\nabla^2\boldsymbol u\|_2^2\right)dt\\
 &\le C(T,q).
\end{aligned}
\end{equation}

By \eqref{a1}$_3$, \eqref{a4}, and elliptic estimates, together with \eqref{n20}, we have
\begin{equation}\label{n59}
\begin{aligned}
 \|\nabla^3\boldsymbol d\|_q
 &\le C_q(1+\|\nabla\boldsymbol d_t\|_q
 +\|\nabla\boldsymbol u\|_q+\|\nabla^2\boldsymbol d\|_q)\\
 &\le C_q\left(1+\|\nabla\boldsymbol d_t\|_q
 +\|\nabla^2\boldsymbol u\|_2^{1-2/q}
 +\|\nabla^3\boldsymbol d\|_2^{1-2/q}\right).
\end{aligned}
\end{equation}
By Gagliardo--Nirenberg interpolation, \eqref{n22} and Young's inequality,
\begin{equation}\label{n61}
\begin{aligned}
 \|\nabla\boldsymbol d_t\|_q^s
 &\le C_q\|\nabla\boldsymbol d_t\|_2^{2s/q}
 \|\nabla^2\boldsymbol d_t\|_2^{(1-2/q)s}
 +C_q\|\nabla\boldsymbol d_t\|_2^s\\
 &\le\sigma\|\nabla^2\boldsymbol d_t\|_2^2
 +C(T,q)\sigma^{-q(q+1)/(q^2+q+2)}+C_q\|\nabla\boldsymbol d_t\|_2^s.
\end{aligned}
\end{equation}
Since $q(q+1)/(q^2+q+2)<1$, integrating and using
\eqref{n20}, \eqref{n22}, \eqref{n33} and H\"older's inequality yield
\begin{equation}\label{n62}
\begin{aligned}
 \int_0^T\|\nabla\boldsymbol d_t\|_q^s\,dt&\le C(T,q),\\
 \int_0^T\sigma\|\nabla\boldsymbol d_t\|_q^2\,dt
 &\le C_q\int_0^T\sigma\left(\|\nabla\boldsymbol d_t\|_2^2
 +\|\nabla^2\boldsymbol d_t\|_2^2\right)dt\le C(T,q).
\end{aligned}
\end{equation}
Since $(1-2/q)s<2$ and $2(1-2/q)<2$, by \eqref{n20},
\eqref{eq:velocity-H2-time-bound}, \eqref{n59} and \eqref{n62},
\begin{equation}\label{n66}
 \int_0^T\left(\|\nabla^3\boldsymbol d\|_q^s
 +t\|\nabla^3\boldsymbol d\|_q^2\right)dt\le C(T,q).
\end{equation}
Finally, by \eqref{a1}$_1$, \eqref{n20} and \eqref{n55},
\begin{equation}\label{n67}
 \sup_{t\le T}\|\rho_t(t)\|_2
 \le C\sup_{t\le T}(\|\nabla\rho(t)\|_q+\|\nabla\boldsymbol u(t)\|_2)
 \le C(T,q).
\end{equation}
Combining these estimates with \eqref{n22} proves \eqref{n51}.
\end{proof}

For later use, differentiating the effective viscous flux gives
\begin{equation}\label{n53}
\nabla\operatorname{div}\boldsymbol u
=\frac{\nabla G}{2\mu+\rho^\beta}
+\frac{\gamma\rho^{\gamma-1}
-\beta\rho^{\beta-1}\operatorname{div}\boldsymbol u}
{2\mu+\rho^\beta}\nabla\rho.
\end{equation}
Since \(0\le\rho\le\rho^*\), \(\beta\ge1\), and \(\gamma>1\),
the factors \((2\mu+\rho^\beta)^{-1}\), \(\beta\rho^{\beta-1}\), and
\(\gamma\rho^{\gamma-1}\) are bounded independently of a positive density
lower bound; here \(\beta\rho^{\beta-1}=1\) when \(\beta=1\).

\section{Proofs of the main theorems}\label{sec:proof-theorem-1-1}

With the a priori estimates obtained above, we now prove the main theorems.

\begin{proof}[Proof of Theorem~\ref{Thm 1.1}]
First, we construct smooth initial data with positive density.
Mollify a nonnegative radial extension of \(\rho_0\), add
\(\varepsilon\), and set
\[
\boldsymbol u_0^\varepsilon=e^{\varepsilon\Delta}\boldsymbol u_0,
\qquad
\boldsymbol d_0^\varepsilon
=\frac{e^{\varepsilon\Delta}\boldsymbol d_0}
       {|e^{\varepsilon\Delta}\boldsymbol d_0|},
\]
using the Dirichlet heat semigroup for \(\boldsymbol u_0\) and the
Neumann heat semigroup for \(\boldsymbol d_0\). For \(0<\varepsilon\le1\),
\begin{align*}
\varepsilon\|\Delta e^{\varepsilon\Delta}\boldsymbol u_0\|_2^2
&\le\int_0^\varepsilon\|\Delta e^{s\Delta}\boldsymbol u_0\|_2^2\,ds
\le\tfrac12\|\nabla\boldsymbol u_0\|_2^2,\\
\varepsilon\|\nabla\Delta e^{\varepsilon\Delta}\boldsymbol d_0\|_2^2
&\le\int_0^\varepsilon\|\nabla\Delta e^{s\Delta}\boldsymbol d_0\|_2^2\,ds
\le\tfrac12\|\Delta\boldsymbol d_0\|_2^2,\\
\|\boldsymbol u_0^\varepsilon\|_{H^2}
&\le C\varepsilon^{-1/2}\|\boldsymbol u_0\|_{H^1},\qquad
\|e^{\varepsilon\Delta}\boldsymbol d_0\|_{H^3}
\le C(1+\varepsilon^{-1/2})\|\boldsymbol d_0\|_{H^2}.
\end{align*}
Strong continuity in \(H^2\hookrightarrow C(\overline\Omega)\) gives
\[
\inf_{\overline\Omega}|e^{\varepsilon\Delta}\boldsymbol d_0|
\ge1-\|e^{\varepsilon\Delta}\boldsymbol d_0-\boldsymbol d_0\|_\infty
\ge\tfrac12
\]
for small \(\varepsilon\). The chain rule and Sobolev product estimates yield
\begin{align*}
\|\nabla^3\boldsymbol d_0^\varepsilon\|_2
&\le C\Bigl(\|\nabla^3e^{\varepsilon\Delta}\boldsymbol d_0\|_2
+\|\nabla^2e^{\varepsilon\Delta}\boldsymbol d_0\|_4
 \|\nabla e^{\varepsilon\Delta}\boldsymbol d_0\|_4
+\|\nabla e^{\varepsilon\Delta}\boldsymbol d_0\|_6^3\Bigr),\\
\|\boldsymbol d_0^\varepsilon\|_{H^3}
&\le C(\|\boldsymbol d_0\|_{H^2})(1+\varepsilon^{-1/2}),\qquad
|\boldsymbol d_0^\varepsilon|=1,\qquad
\partial_n\boldsymbol d_0^\varepsilon=0.
\end{align*}
The approximations preserve \eqref{a6} and satisfy
\begin{align}
\rho_0^\varepsilon&\ge\varepsilon,\qquad
\rho_0^\varepsilon\in H^2,\qquad
\rho_0^\varepsilon\to\rho_0\quad\text{in }W^{1,q},\notag\\*
\boldsymbol u_0^\varepsilon&\in H^2\cap H_0^1,\qquad
\boldsymbol u_0^\varepsilon\to\boldsymbol u_0\quad\text{in }H_0^1,\notag\\*
\boldsymbol d_0^\varepsilon&\in H^2(\Omega;\mathbb S^2),\qquad
\boldsymbol d_0^\varepsilon\to\boldsymbol d_0\quad\text{in }H^2.
\label{d12}
\end{align}
Lemma~\ref{lem:local} gives a local solution with maximal lifespan
\(T_\varepsilon^*>0\).
The data just constructed are smooth, although only their \(H^2\)
regularity is required by the local theorem. For each fixed
\(\varepsilon>0\), their higher regularity is propagated on a short
interval by \eqref{a1} and parabolic estimates with \eqref{a4}. To justify the differentiated estimates below,
one first regularizes the equations and then passes to the local
solution using uniqueness. By \eqref{a1}$_2$ and \eqref{a1}$_3$, the
positive initial density and the smoothed data give
\[
\boldsymbol u_t^\varepsilon(0)\in L^2,\qquad
\boldsymbol d_t^\varepsilon(0)\in H^1.
\]
Differentiating \eqref{a1}$_2$ and \eqref{a1}$_3$ with respect to $t$ and using elliptic estimates, we obtain, for sufficiently small $t_0>0$,
\[
\boldsymbol u^\varepsilon\in L^2(0,t_0;H^3).
\]
By \eqref{a1}$_1$,
\[
\frac{d}{dt}\|\rho^\varepsilon\|_{H^2}
\le C\|\boldsymbol u^\varepsilon\|_{H^3}
       \|\rho^\varepsilon\|_{H^2},
\]
which yields \(\rho^\varepsilon\in C([0,t_0];H^2)\).
These estimates are used only for the positive-density approximation and may depend on \(\varepsilon\). The estimates used to pass to the limit as \(\varepsilon\to0\) are independent of \(\varepsilon\).

Next, we show that the approximate solution exists globally.
By \eqref{d12},
\[
\sup_{\varepsilon}\bigl(
\|\rho_0^\varepsilon\|_{W^{1,q}}
+\|\boldsymbol u_0^\varepsilon\|_{H^1}
+\|\boldsymbol d_0^\varepsilon\|_{H^2}\bigr)<\infty,
\qquad
\int_\Omega\rho_0^\varepsilon\,dx\longrightarrow\int_\Omega\rho_0\,dx>0.
\]
Propositions~\ref{Prop 4.1} and~\ref{Prop 4.5}, followed by
\eqref{n20}, \eqref{n22}, \eqref{n42}, and \eqref{n51}, give, uniformly
in \(\varepsilon\) for \(T<T_\varepsilon^*\),
\begin{align*}
&0\le\rho^\varepsilon \le\rho^*,\qquad
\sup_{0\le t\le T}\bigl(
\|\boldsymbol u^\varepsilon\|_{H^1}^2
+\|\nabla\boldsymbol d^\varepsilon\|_{H^1}^2\bigr)\le C,\\
&\sup_{0\le t\le T}\Bigl[\|\nabla\rho^\varepsilon\|_q
+t\bigl(\|\nabla^2\boldsymbol u^\varepsilon\|_2^2
+\|\nabla^3\boldsymbol d^\varepsilon\|_2^2\bigr)\Bigr]
\le C(T,q),\\
&\int_0^T\Bigl(\|\nabla\boldsymbol u^\varepsilon\|_\infty^{1+1/q}
+t\|\nabla\dot{\boldsymbol u}^\varepsilon\|_2^2
+t\|\boldsymbol u_t^\varepsilon\|_{H^1}^2\Bigr)\,dt
\le C(T,q).
\end{align*}
Suppose, to the contrary, that \(T_\varepsilon^*<\infty\). To apply Lemma~\ref{lem:local} at \(T_\varepsilon^*\), we need to preserve the positive lower bound of the density and the $H^2$ regularity of the approximate solution. Integrating \eqref{a1}$_1$ along the characteristics, we have
\begin{align}
&\rho^\varepsilon(x,t)
\ge\varepsilon\exp\!\left(
-\int_0^{T_\varepsilon^*}
\|\operatorname{div}\boldsymbol u^\varepsilon(s)\|_\infty\,ds
\right)=:c_\varepsilon>0.
\label{d13}
\end{align}
Fix \(t_0>0\) in the local existence interval and omit the superscript
\(\varepsilon\) below. The constants may depend on
\(\varepsilon,t_0,T_\varepsilon^*\), but not on \(t<T_\varepsilon^*\).
Since $\sigma(t)\ge\min\{1,t_0\}>0$ on $[t_0,T_\varepsilon^*)$, the preceding estimates give
\begin{align*}
\sup_{t_0\le t<T_\varepsilon^*}
\bigl(\|\nabla\rho\|_q+\|\boldsymbol u\|_{H^2}
+\|\boldsymbol d\|_{H^3}\bigr)&\le C,\\
\int_{t_0}^{T_\varepsilon^*}
\bigl(1+\|\nabla\boldsymbol u\|_\infty
+\|\nabla\dot{\boldsymbol u}\|_2\bigr)\,dt&\le C.
\end{align*}
It remains to bound $\|\nabla^2\rho\|_2$. By \eqref{b40}, \eqref{a6}, and
\(\dot{\boldsymbol u}|_{\partial\Omega}=0\),
\begin{align}
&\quad \|\nabla^2G\|_2+\|\nabla^2\omega\|_2\\
&\le C\left\|\nabla\!\left(
\rho\dot{\boldsymbol u}+(\nabla\boldsymbol d)^T\Delta\boldsymbol d
\right)\right\|_2\notag\\*
&\le C\Bigl(\|\rho\|_\infty\|\nabla\dot{\boldsymbol u}\|_2
+\|\nabla\rho\|_q\|\dot{\boldsymbol u}\|_{2q/(q-2)}\notag\\*
&\quad +\|\nabla^2\boldsymbol d\|_4^2
+\|\nabla\boldsymbol d\|_\infty\|\nabla^3\boldsymbol d\|_2\Bigr)\notag\\*
&\le C\bigl(1+\|\nabla\dot{\boldsymbol u}\|_2\bigr).
\label{d15}
\end{align}
Since \(c_\varepsilon\le\rho\le\rho^*\) and
\[
\|\nabla\rho\|_4^2\le C(1+\|\nabla^2\rho\|_2),
\]
by \eqref{n53} and the Dirichlet elliptic estimate, we have
\begin{align}
\|\nabla^3\boldsymbol u\|_2
&\le C\left(
\left\|\nabla^2\!\left(\frac{G+P-\overline P}{2\mu+\rho^\beta}\right)\right\|_2
+\|\nabla^2\omega\|_2+\|\boldsymbol u\|_{H^2}\right)\notag\\*
&\le C\bigl(1+\|\nabla\dot{\boldsymbol u}\|_2\bigr)
          \bigl(1+\|\nabla^2\rho\|_2\bigr).
\label{d17}
\end{align}
Differentiating \eqref{a1}$_1$ twice in space and using
\eqref{d17}, as in \cite[Section~4.1]{HM25}, we obtain
\begin{align}
\frac{d}{dt}\|\nabla^2\rho\|_2
&\le C\|\nabla\boldsymbol u\|_\infty\|\nabla^2\rho\|_2
+C\|\nabla\rho\|_q\|\nabla^2\boldsymbol u\|_{2q/(q-2)}\notag\\*
&\quad+C\|\rho\|_\infty\|\nabla^3\boldsymbol u\|_2\notag\\*
&\le C\bigl(1+\|\nabla\boldsymbol u\|_\infty
+\|\nabla\dot{\boldsymbol u}\|_2\bigr)
\bigl(1+\|\nabla^2\rho\|_2\bigr).
\label{d18}
\end{align}
Hence
\begin{align*}
1+\|\nabla^2\rho(t)\|_2
&\le\bigl(1+\|\nabla^2\rho(t_0)\|_2\bigr)\nobreak\\*
&\quad\times\exp\!\left[
C\int_{t_0}^t\bigl(1+\|\nabla\boldsymbol u\|_\infty
+\|\nabla\dot{\boldsymbol u}\|_2\bigr)\,ds\right]\le C,
\end{align*}
where the estimate is first applied to the regularized transport
equations. Its bound propagates the initial \(H^2\) regularity of
\(\rho\) throughout \([t_0,T_\varepsilon^*)\). Consequently,
\begin{align}
\sup_{t_0\le t<T_\varepsilon^*}
\left(\|\rho^\varepsilon(t)\|_{H^2}
+\|\boldsymbol u^\varepsilon(t)\|_{H^2}
+\|\boldsymbol d^\varepsilon(t)\|_{H^2}\right)
&\le C_{\varepsilon,t_0,T_\varepsilon^*}.
\label{eq:approximate-H2-bound}
\end{align}
Thus the norms required by the \(H^2\)-data local theorem remain
bounded. The \(H^3\) bound for \(\boldsymbol d\) used in
\eqref{d15} is a positive-time consequence of \eqref{n22}, rather
than an assumption of Lemma~\ref{lem:local}.

We construct terminal data at \(T_\varepsilon^*\) and apply the local
theorem at that time. By \eqref{a1}$_1$, \eqref{eq:approximate-H2-bound}, and
\eqref{n22}, \eqref{n51}, we have
\begin{align*}
\rho_t&\in L^\infty(t_0,T_\varepsilon^*;H^1),\\
\boldsymbol u_t&\in L^2(t_0,T_\varepsilon^*;H^1),\qquad
\boldsymbol d_t\in L^2(t_0,T_\varepsilon^*;H^2).
\end{align*}
For the last assertion, \eqref{a1}$_3$ and \eqref{n20}
control \(\|\boldsymbol d_t\|_2\), while \eqref{n22}
controls its spatial derivatives on \([t_0,T_\varepsilon^*)\).
Consequently there are terminal values such that, as
\(t\uparrow T_\varepsilon^*\),
\begin{align}
\rho(t)&\longrightarrow\rho_*\quad\text{in }H^1,\qquad
\boldsymbol u(t)\longrightarrow\boldsymbol u_*\quad\text{in }H^1,
\notag\\*
\boldsymbol d(t)&\longrightarrow\boldsymbol d_*\quad\text{in }H^2.
\label{eq:terminal-data-traces}
\end{align}
The uniform bounds and weak compactness give
\begin{equation}
\begin{gathered}
\rho_*\in H^2,\qquad \rho_*\ge c_\varepsilon>0,\qquad
\boldsymbol u_*\in H^2\cap H_0^1,\\
\boldsymbol d_*\in H^2(\Omega;\mathbb S^2),\qquad
\partial_n\boldsymbol d_*=0.
\end{gathered}
\label{eq:terminal-local-data}
\end{equation}
They retain the symmetry \eqref{a6}. Applying
Lemma~\ref{lem:local} at the initial time \(T_\varepsilon^*\)
therefore produces a solution on
\([T_\varepsilon^*,T_\varepsilon^*+\tau]\) for some \(\tau>0\).

By \eqref{n22} and weak compactness, we also have
\(\boldsymbol d_*\in H^3\). The time derivatives at $T_\varepsilon^*$ are determined by \eqref{a1}$_2$ and \eqref{a1}$_3$; the functions
\begin{align*}
\boldsymbol U_*={}&\rho_*^{-1}\Bigl[
\mu\Delta\boldsymbol u_*
+\nabla\bigl((\mu+\rho_*^\beta)\operatorname{div}\boldsymbol u_*\bigr)
\\*
&\qquad\qquad
-\nabla(\rho_*^\gamma)-\operatorname{div}S(\boldsymbol d_*)\Bigr]
-\boldsymbol u_*\cdot\nabla\boldsymbol u_*,\\
\boldsymbol D_*={}&\Delta\boldsymbol d_*
-\boldsymbol u_*\cdot\nabla\boldsymbol d_*
+|\nabla\boldsymbol d_*|^2\boldsymbol d_*,
\end{align*}
belong to \(L^2\) and \(H^1\), respectively. Differentiating \eqref{a1}$_2$ and \eqref{a1}$_3$
with respect to \(t\), multiplying by \(\boldsymbol u_t\) and \(\boldsymbol
d_t-\Delta\boldsymbol d_t\), respectively, and integrating, we obtain on a possibly shorter
interval
\[
\boldsymbol u_t\in L^\infty L^2\cap L^2H_0^1,\qquad
\boldsymbol d_t\in L^\infty H^1\cap L^2H^2.
\]
These estimates are justified by regularization, with initial terms
controlled by \(\boldsymbol U_*\) and \(\boldsymbol D_*\).
Together with the elliptic estimates and the transport estimate,
they preserve the positive-time regularity across the joining time.
In particular, no new singular time weight is introduced at
\(T_\varepsilon^*\).
By \eqref{eq:terminal-data-traces}, the density, momentum, and director agree at \(T_\varepsilon^*\). Hence the two solutions can be joined to give a strong solution beyond \(T_\varepsilon^*\),
contradicting its maximality. Hence
\(T_\varepsilon^*=\infty\).

We now pass to the limit as \(\varepsilon\to0\). For any finite
\(T\), the uniform estimates and the compactness argument
\cite{Simon86,MY26} give a subsequence such that
\begin{align}
\rho^\varepsilon&\to\rho
\quad\text{in }C([0,T];C^\alpha(\overline\Omega)),
\qquad 0<\alpha<1-\frac2q,
\label{d19}\\*
\boldsymbol u^\varepsilon&\to\boldsymbol u
\quad\text{in }L^2(0,T;H^1),
\label{d20}\\*
\boldsymbol d^\varepsilon&\to\boldsymbol d
\quad\text{in }L^2(0,T;H^2).
\label{d21}
\end{align}
For \eqref{d20}, compactness on \([t_0,T]\) follows from
\[
\sqrt t\,\boldsymbol u_t^\varepsilon\in L^2(0,T;H^1),
\]
while
\[
\sup_\varepsilon\int_0^{t_0}
\|\boldsymbol u^\varepsilon\|_{H^1}^2\,dt\le Ct_0\longrightarrow0.
\]
Moreover,
\begin{align*}
&\|S(\boldsymbol d^\varepsilon)-S(\boldsymbol d)\|_{L^1(0,T;L^2)}\\
&\quad\le C\bigl(
\|\nabla\boldsymbol d^\varepsilon\|_{L^2(0,T;L^4)}
+\|\nabla\boldsymbol d\|_{L^2(0,T;L^4)}\bigr)
\|\nabla(\boldsymbol d^\varepsilon-\boldsymbol d)\|_{L^2(0,T;L^4)}
\longrightarrow0.
\end{align*}
Passing to the limit and taking a diagonal subsequence gives a global
solution preserving \eqref{a6}, the boundary conditions, and
\(|\boldsymbol d|=1\). By \eqref{a1}, \eqref{n42}, \eqref{n51}, and time interpolation, we have
\begin{align*}
\nabla\boldsymbol u\in L^1(0,T;L^\infty),\quad
\nabla\operatorname{div}\boldsymbol u\in L^1(0,T;L^q)
&\ \Longrightarrow\ \rho\in C([0,T];W^{1,q}),\\
\boldsymbol d\in L^2(0,T;H^3),\quad
\boldsymbol d_t\in L^2(0,T;H^1)
&\ \Longrightarrow\ \boldsymbol d\in C([0,T];H^2).
\end{align*}
By \eqref{n20} and \eqref{n51},
\begin{align*}
&\partial_t(\rho^\varepsilon\boldsymbol u^\varepsilon)
=\rho_t^\varepsilon\boldsymbol u^\varepsilon
+\rho^\varepsilon\bigl(\dot{\boldsymbol u}^\varepsilon
-\boldsymbol u^\varepsilon\cdot\nabla\boldsymbol u^\varepsilon\bigr),\\
&\sup_\varepsilon\Bigl(
\|\rho^\varepsilon\boldsymbol u^\varepsilon\|_{L^\infty(0,T;H^1)}
+\|\partial_t(\rho^\varepsilon\boldsymbol u^\varepsilon)\|_{L^2(0,T;L^2)}
\Bigr)\le C(T,q).
\end{align*}
Thus
\[
\rho^\varepsilon\boldsymbol u^\varepsilon\to\rho\boldsymbol u
\qquad\text{in } C([0,T];L^2),
\]
and \eqref{d12} gives
\[
\rho(0)=\rho_0,\qquad
(\rho\boldsymbol u)(0)=\rho_0\boldsymbol u_0,\qquad
\boldsymbol d(0)=\boldsymbol d_0.
\]
The remaining estimates in \eqref{a10} and \eqref{a11} follow by
weak lower semicontinuity.

Finally, we prove uniqueness. For two solutions with the same
initial data, set
\begin{align}
\varrho=\rho_1-\rho_2,\qquad
\boldsymbol U=\boldsymbol u_1-\boldsymbol u_2,\qquad
\boldsymbol\Phi=\boldsymbol d_1-\boldsymbol d_2.
\label{d23}
\end{align}
By \eqref{a1}$_1$ for the two solutions, we have
\begin{align}
\frac{d}{dt}\|\varrho\|_2
&\le C\|\nabla\boldsymbol u_2\|_\infty\|\varrho\|_2
+C_T\|\nabla\boldsymbol U\|_2,
\label{d25}\\*
\|\varrho(t)\|_2^2
&\le C_Tt\int_0^t\|\nabla\boldsymbol U(s)\|_2^2\,ds.
\label{d26}
\end{align}
Multiplying the difference of \eqref{a1}$_2$ for the two solutions by
\(\boldsymbol U\) and that of \eqref{a1}$_3$ by
\(\eta(\boldsymbol\Phi-\Delta\boldsymbol\Phi)\), respectively, and
integrating by parts over \(\Omega\), we obtain, for sufficiently small
\(\eta>0\),
\begin{align}
\frac{d}{dt}E(t)+\|\nabla\boldsymbol U\|_2^2
&\le C_T\bigl(1+\|\nabla\boldsymbol u_2\|_\infty\bigr)E(t)+C_T\bigl(1+\|\operatorname{div}\boldsymbol u_2\|_\infty^2
+\|\nabla\dot{\boldsymbol u}_2\|_2^2\bigr)\|\varrho\|_2^2,
\label{d31}
\end{align}
where
\[
E(t)=\int_\Omega\rho_1|\boldsymbol U|^2\,dx
+\eta\|\boldsymbol\Phi\|_{H^1}^2.
\]
Here we have used the following estimates:
\begin{align}
\|S(\boldsymbol d_1)-S(\boldsymbol d_2)\|_2
&\le C\bigl(\|\nabla\boldsymbol d_1\|_\infty
+\|\nabla\boldsymbol d_2\|_\infty\bigr)
\|\nabla\boldsymbol\Phi\|_2,
\label{d28}
\end{align}
\begin{align*}
|\rho_1^\gamma-\rho_2^\gamma|+|\rho_1^\beta-\rho_2^\beta|
&\le C|\varrho|,\\
\left|\int_\Omega\varrho\,\dot{\boldsymbol u}_2\cdot\boldsymbol U\,dx\right|
&\le C\|\varrho\|_2\|\nabla\dot{\boldsymbol u}_2\|_2
\|\nabla\boldsymbol U\|_2.
\end{align*}
Set
\begin{align}
Z(t)&=E(t)+\frac c2\int_0^t\|\nabla\boldsymbol U(s)\|_2^2\,ds.
\label{eq:uniqueness-functional}
\end{align}
By \eqref{d26} and \eqref{d31},
\begin{align}
Z'(t)&\le C_T\Bigl[1+\|\nabla\boldsymbol u_2\|_\infty
+t\bigl(\|\operatorname{div}\boldsymbol u_2\|_\infty^2
+\|\nabla\dot{\boldsymbol u}_2\|_2^2\bigr)\Bigr]Z(t).
\label{d32}
\end{align}
Equations \eqref{n22}, \eqref{n42}, and \eqref{n49} give
\[
\int_0^T\Bigl[1+\|\nabla\boldsymbol u_2\|_\infty
+t\bigl(\|\operatorname{div}\boldsymbol u_2\|_\infty^2
+\|\nabla\dot{\boldsymbol u}_2\|_2^2\bigr)\Bigr]dt<\infty.
\]
By \eqref{a5} and \eqref{a10}, we have
\begin{align*}
\|\rho_1\boldsymbol U\|_2
&\le\|\rho_1\boldsymbol u_1-\rho_2\boldsymbol u_2\|_2
+\|\varrho\|_2\|\boldsymbol u_2\|_\infty\longrightarrow0,\\
E(t)&\le\|\rho_1\boldsymbol U\|_2\|\boldsymbol U\|_2
+\eta\|\boldsymbol\Phi\|_{H^1}^2\longrightarrow0
\qquad(t\rightarrow 0).
\end{align*}
Hence \(Z(0)=0\), and Gr\"onwall's and Poincar\'e's inequalities yield
\[
Z=0\quad\Longrightarrow\quad
\varrho=0,\qquad\boldsymbol U=0,\qquad\boldsymbol\Phi=0,
\]
which completed the proof of uniqueness.
\end{proof}

\begin{proof}[Proof of Theorem~\ref{thm:exponential-decay}]
Let \((\rho,\boldsymbol u,\boldsymbol d)\) be the solution of
Theorem~\ref{Thm 1.1}, and write
\[
\mathcal F(t)=E(t)-\eta\int_\Omega
\rho\boldsymbol u\cdot\mathcal B(\rho-\rho_s)\,dx.
\]
By \eqref{a1}$_1$,
\[
\int_\Omega(\rho-\rho_s)\,dx=0,
\]
so Lemma~\ref{Lem 2.5} applies. The constants in this proof depend only on the quantities listed in
Theorem~\ref{thm:exponential-decay} for \(C\) and \(\kappa\). By
\eqref{eq:cross-relative-energy}, a sufficiently small \(\eta>0\) gives
\begin{equation}\label{eq:modified-energy-equivalence}
\tfrac12 E(t)\le\mathcal F(t)\le\tfrac32 E(t).
\end{equation}
Combining \eqref{a47} with
\eqref{eq:pointwise-pressure-compensation} and choosing
\(\eta C\le\min\{\mu/2,1/2\}\), we obtain
\begin{equation}\label{eq:modified-energy-dissipation}
\mathcal F'(t)+\tfrac\mu2\|\nabla\boldsymbol u\|_2^2
+\tfrac12\|\Delta\boldsymbol d+|\nabla\boldsymbol d|^2\boldsymbol d\|_2^2+\eta c\|\rho-\rho_s\|_2^2\le0.
\end{equation}
By \eqref{eq:energy-dissipation-coercivity} and \eqref{eq:modified-energy-equivalence}, there
exists \(\kappa>0\) such that
\begin{equation}\label{eq:modified-energy-exponential-ode}
\mathcal F'(t)+2\kappa\mathcal F(t)\le0.
\end{equation}

To integrate \eqref{eq:modified-energy-exponential-ode} from the initial time, we first show that $\mathcal F(s)\to\mathcal F(0)$ as $s\to0$. By Theorem~\ref{Thm 1.1} and \(q>2\), \(\rho(s)\to\rho_0\) uniformly
as \(s\rightarrow 0\). By \eqref{a10}, we have
\[
\begin{aligned}
&\quad \|\sqrt{\rho(s)}(\boldsymbol u(s)-\boldsymbol u_0)\|_2^2\\
&\le\left(\|\rho(s)\boldsymbol u(s)-\rho_0\boldsymbol u_0\|_2
+\|\rho(s)-\rho_0\|_\infty\|\boldsymbol u_0\|_2\right)
\|\boldsymbol u(s)-\boldsymbol u_0\|_2\longrightarrow0,
\end{aligned}
\]
using the uniform \(L^2\) bound for \(\boldsymbol u(s)\).
Since
\[
\|(\sqrt{\rho(s)}-\sqrt{\rho_0})\boldsymbol u_0\|_2^2
\le\|\rho(s)-\rho_0\|_\infty\|\boldsymbol u_0\|_2^2\to0,
\]
we obtain
\[
\sqrt{\rho(s)}\,\boldsymbol u(s)\to
\sqrt{\rho_0}\,\boldsymbol u_0\qquad\text{in }L^2.
\]
By \eqref{a10} and the definition of the relative energy, \(E(s)\to E(0)\). By \eqref{a10} and \(\mathcal B\colon
L_0^2\to H_0^1\), the second term in \(\mathcal F(s)\) also converges to its value at \(s=0\).
Integrating \eqref{eq:modified-energy-exponential-ode} from \(s\) to \(t\)
and letting \(s\rightarrow 0\), we conclude that
\begin{equation}\label{eq:energy-exponential-proof}
E(t)\le2\mathcal F(0)e^{-2\kappa t}\le3E(0)e^{-2\kappa t}.
\end{equation}
By \eqref{eq:relative-energy-equivalence},
\begin{equation}\label{eq:basic-norms-exponential}
\|\rho(t)-\rho_s\|_2^2
+\|\sqrt{\rho(t)}\,\boldsymbol u(t)\|_2^2
+\|\nabla\boldsymbol d(t)\|_2^2\le CE(0)e^{-2\kappa t}.
\end{equation}
Integrating \eqref{eq:modified-energy-dissipation} over \([t,\infty)\)
also yields
\begin{equation}\label{eq:dissipation-tail-exponential}
\int_t^\infty\!\left(\|\rho-\rho_s\|_2^2
+\|\nabla\boldsymbol u\|_2^2+\|\boldsymbol\tau\|_2^2\right)ds
\le C\mathcal F(t)\le CE(0)e^{-2\kappa t}.
\end{equation}

The Gagliardo--Nirenberg and Young inequalities, together with the
uniform bound \eqref{a11}, give
\begin{equation}\label{eq:unweighted-velocity-comparison}
\begin{aligned}
\rho_s\|\boldsymbol u\|_2^2
&\le\|\sqrt\rho\,\boldsymbol u\|_2^2
+C\|\rho-\rho_s\|_2\|\boldsymbol u\|_2\|\nabla\boldsymbol u\|_2\\
&\le\|\sqrt\rho\,\boldsymbol u\|_2^2
+\tfrac{\rho_s}2\|\boldsymbol u\|_2^2+C\|\rho-\rho_s\|_2^2.
\end{aligned}
\end{equation}
Since \(\rho_s>0\), absorption and \eqref{eq:basic-norms-exponential} imply
\begin{equation}\label{eq:unweighted-velocity-exponential}
\|\boldsymbol u(t)\|_2^2
\le C\left(\|\sqrt{\rho(t)}\,\boldsymbol u(t)\|_2^2
+\|\rho(t)-\rho_s\|_2^2\right)\le CE(0)e^{-2\kappa t}.
\end{equation}

Integrating \eqref{a1}$_3$ over \(\Omega\) and using \eqref{a4}, we obtain
\begin{equation}\label{eq:director-average-derivative}
\begin{aligned}
\frac{d}{dt}\overline{\boldsymbol d}(t)
&=\frac1{|\Omega|}\int_\Omega
\left(|\nabla\boldsymbol d|^2\boldsymbol d
-\boldsymbol u\cdot\nabla\boldsymbol d\right)dx,\\
\left|\frac{d}{dt}\overline{\boldsymbol d}(t)\right|
&\le C\left(\|\nabla\boldsymbol d(t)\|_2^2
+\|\boldsymbol u(t)\|_2\|\nabla\boldsymbol d(t)\|_2\right)
\le CE(0)e^{-2\kappa t},
\end{aligned}
\end{equation}
by \(|\boldsymbol d|=1\), \eqref{eq:basic-norms-exponential}, and
\eqref{eq:unweighted-velocity-exponential}. Hence its mean converges to
a vector \(\boldsymbol d_\infty\), with
\begin{equation}\label{eq:director-average-limit}
|\overline{\boldsymbol d}(t)-\boldsymbol d_\infty|
\le\int_t^\infty|\overline{\boldsymbol d}'(s)|\,ds
\le CE(0)e^{-2\kappa t}.
\end{equation}
Poincar\'e's inequality then gives
\begin{equation}\label{eq:director-H1-limit}
\|\boldsymbol d(t)-\boldsymbol d_\infty\|_{H^1}
\le C\|\nabla\boldsymbol d(t)\|_2
+C|\overline{\boldsymbol d}(t)-\boldsymbol d_\infty|
\le Ce^{-\kappa t}.
\end{equation}
Moreover,
\begin{equation}\label{eq:director-limit-unit-length}
1-|\overline{\boldsymbol d}(t)|^2
=\frac1{|\Omega|}\|\boldsymbol d(t)-\overline{\boldsymbol d}(t)\|_2^2
\le C\|\nabla\boldsymbol d(t)\|_2^2\longrightarrow0,
\end{equation}
so \(\boldsymbol d_\infty\in\mathbb S^2\). Equations
\eqref{eq:basic-norms-exponential},
\eqref{eq:unweighted-velocity-exponential}, and
\eqref{eq:director-H1-limit} prove \eqref{eq:decay-theorem-norms};
\eqref{eq:energy-exponential-proof} proves \eqref{eq:decay-theorem-energy}.
All constants are independent of the final time and a positive density
lower bound.
\end{proof}

\renewcommand{\bibliofont}{\fontsize{10pt}{13pt}\selectfont}

\end{document}